\documentclass[11pt]{article}
\usepackage[a4paper,margin=28mm]{geometry}
\usepackage{amsmath,amssymb,amsthm,mathtools}

\makeatletter
\renewenvironment{proof}[1][\proofname]{%
   \par\pushQED{\qed}\normalfont%
   \topsep6\p@\@plus6\p@\relax
   \trivlist\item[\hskip\labelsep\bfseries#1\@addpunct{.}]%
   \ignorespaces
}{%
   \popQED\endtrivlist\@endpefalse
}
\makeatother

\usepackage[numbers,sort&compress]{natbib}
\usepackage[hyperfootnotes=false,colorlinks,citecolor=blue,urlcolor=blue,linkcolor=blue]{hyperref}
\hypersetup{pdftitle={Spatial extremes and high peaks of one-dimensional super-Brownian motion},pdfauthor={Jieliang Hong}}

\numberwithin{equation}{section}

\theoremstyle{plain}
\newtheorem{theorem}{Theorem}[section]
\newtheorem{proposition}[theorem]{Proposition}
\newtheorem{lemma}[theorem]{Lemma}
\newtheorem{corollary}[theorem]{Corollary}
\theoremstyle{definition}

\newtheorem{remark}[theorem]{Remark}

\newcommand{\R}{\mathbb{R}}
\newcommand{\N}{\mathbb{N}}
\newcommand{\Pp}{\mathbb{P}}
\newcommand{\Ee}{\mathbb{E}}
\newcommand{\Cov}{\operatorname{Cov}}
\newcommand{\Var}{\operatorname{Var}}

\newcommand{\DimH}{\operatorname{Dim}_{\mathrm H}}
\newcommand{\one}{\mathbf{1}}
\newcommand{\cF}{\mathcal{F}}
\newcommand{\cP}{\mathcal{P}}
\newcommand{\cS}{\mathcal{S}}

\newcommand{\eps}{\varepsilon}

\makeatletter
\def\keywords{\xdef\@thefnmark{}\@footnotetext}
\makeatother

\title{Spatial extremes and high peaks of one-dimensional super-Brownian motion}
\author{Jieliang Hong\textsuperscript{*}}
\date{\small\itshape
  \textsuperscript{*}Department of Mathematics, Southern University of Science and Technology,\\
  Shenzhen, China\\
  E-mail: \texttt{hongjl@sustech.edu.cn}}

\begin{document}
\maketitle
\keywords{Jieliang Hong was supported by the National Natural Science Foundation of China (Grant No.~12571150).}

\begin{abstract}
We establish exact first-order asymptotics and a second-order expansion for the spatial extremes of one-dimensional super-Brownian motion with quadratic branching. For each fixed time $t>0$ and constant initial density $q>0$, we use the asymptotic growth of the cumulants of the one-point density to identify a universal constant $\rho$ that determines the exact exponential rate of the one-point tail. We prove that the spatial maximum $M_t^{(q)}(R)$ over $[-R,R]$ satisfies $M_t^{(q)}(R)/(\sqrt t\log R)\to\rho$ almost surely and determine the linear macroscopic Hausdorff dimension spectrum of the high peaks. We further obtain the almost-sure expansion
\[
\begin{aligned}
 M_t^{(q)}(R)
 &=\rho\sqrt t\,\log R\\
 &\quad+\rho(36\pi^2q^2)^{1/3}t^{1/6}
       (\log R\log\log R)^{1/3}\\
 &\quad+o\bigl((\log R\log\log R)^{1/3}\bigr).
\end{aligned}
\]
The leading coefficient is independent of $q$, while the second-order coefficient is proportional to $q^{2/3}$. The peak set at the leading critical height is almost surely unbounded and has macroscopic dimension zero.

The second-order analysis relies on the precise singular behavior of the cumulant generating function, obtained by integrating the blow-up profile of a semilinear heat equation. The L\'evy structure of the one-point law then yields a matching two-term tail expansion. We also establish a general result transferring such tail expansions to almost-sure two-term maximum laws for stationary associated random fields.
\end{abstract}

\section{Introduction}\label{s1}
Consider a population that spreads by Brownian motion and undergoes critical branching. If the population starts at uniform density, its mean density remains constant in space and time. At a fixed time, how high is the largest local density we encounter as we observe successively larger intervals? How does the answer depend on the initial density?

We first establish the exact first-order laws for one-dimensional super-Brownian motion with constant positive initial density. We identify the exponential rate of the one-point tail, prove an almost-sure limit for the logarithmically normalized spatial maximum, and determine the macroscopic dimension spectrum of the high peaks. These laws have a common constant, which we construct from the asymptotic growth of the cumulants. We then determine the second-order tail and spatial maximum, obtaining an explicit correction that depends on the initial density. This further analysis also decides whether peaks cross the leading critical height arbitrarily far from the origin.

Let $X^f$ be one-dimensional Dawson--Watanabe super-Brownian motion with initial measure $f(x)\,dx$ and branching mechanism $\psi(\lambda)=\lambda^2/2$, where $f$ is bounded, Borel, and nonnegative. Its positive-time density has a jointly continuous version satisfying
\begin{equation}\label{e1.1}
 u^f(t,x)=P_tf(x)+\int_0^t\int_\R
 p_{t-s}(x-y)\sqrt{u^f(s,y)}\,W(ds,dy),
\end{equation}
where $P_t$ is the heat semigroup with kernel $p_t(x)=(2\pi t)^{-1/2}e^{-x^2/(2t)}$ and $W$ is space--time white noise. See \cite{KonnoShiga1988,Reimers1989,Perkins2002,Walsh1986}. For $f\equiv q>0$, we write $u^{(q)}$, and put $u=u^{(1)}$. Thus
\begin{equation}\label{e1.2}
 \partial_tu=\tfrac12\partial_{xx}u+\sqrt u\,\dot W,
 \qquad u(0,x)=1.
\end{equation}
For any $R>0$, the spatial average $(2R)^{-1}\int_{-R}^R u^{(q)}(t,x)\,dx$ has mean $q$. We ask how the largest density in the same interval grows with $R$ and how widely scattered the high peaks are. Every almost-sure assertion below is for fixed deterministic $t>0$ and fixed initial data.

The starting point is the tail at a single spatial location. For the unit initial density and any fixed $t>0$, Hu, Wang, Xia, and Zheng \cite[Proposition~1.4]{HuWangXiaZheng2024} prove that
\[
 -C_1\le
 \liminf_{y\to\infty}\frac{\sqrt t}{y}\log\Pp\{u(t,0)>y\}
 \le
 \limsup_{y\to\infty}\frac{\sqrt t}{y}\log\Pp\{u(t,0)>y\}
 \le -C_2
\]
for positive constants $C_1$ and $C_2$. Thus the exponential cost of a high value is of order $y/\sqrt t$. The bounds leave open whether the normalized logarithmic tail converges and, if it does, what its limit is.

To see how this estimate suggests a spatial scale, count the exceedances on the positive integer grid:
\[
 N_R(y)=\sum_{j=1}^{\lfloor R\rfloor}\one_{\{u(t,j)>y\}},
 \qquad
 \Ee N_R(y)=\lfloor R\rfloor\,\Pp\{u(t,0)>y\}.
\]
The second equality uses stationarity. For any $c_1>C_1$ and $0<c_2<C_2$, the tail bounds imply that at height $y=a\sqrt t\log R$,
\[
 \lfloor R\rfloor R^{-c_1a}
 \le \Ee N_R(a\sqrt t\log R)
 \le \lfloor R\rfloor R^{-c_2a}
\]
for all sufficiently large $R$. The upper bound tends to zero for $a>1/c_2$, while the lower bound diverges for $a<1/c_1$. This suggests the scale $\sqrt t\log R$. To establish an almost-sure law for the continuous maximum, one must also control the oscillations between grid points and show that sufficiently many separated samples produce an exceedance. The expectation alone does not give the latter conclusion.

Chen and Xia \cite[Theorems~1.8 and~1.11]{ChenXia2026} develop upper bounds for stochastic heat equations with sublinear noise coefficients. Their spatial argument combines one-point tail estimates with bounds on oscillations over unit neighborhoods, then uses the Borel--Cantelli lemma. For the super-Brownian coefficient and unit initial density, their spatial upper bound is of order $\sqrt t\log R$ for fixed $t>1$. In their discussion of spatial asymptotics they also identify the matching lower order as an open direction of that work. These results and the two-sided marginal bounds explain why a logarithmic spatial scale is natural. Theorem~\ref{t1.1} establishes the corresponding exact first-order laws. It identifies a common constant for the marginal exponential rate and the almost-sure spatial maximum, proves the matching spatial lower bound, and determines the macroscopic dimension spectrum. Theorem~\ref{t1.2} then goes beyond these first-order laws to give the precise second-order tail and spatial correction.

\subsection{Exact first-order tails, spatial maxima, and high peaks}
Set
\begin{equation}\label{e1.3}
 M_t^f(R)=\sup_{|x|\le R}u^f(t,x),\qquad
 \cP_t^f(a)=\{x\ge e:u^f(t,x)\ge a\sqrt t\log x\},\quad a>0.
\end{equation}
For $f\equiv q>0$, we write $M_t^{(q)}(R)$ and $\cP_t^{(q)}(a)$; for $q=1$, we omit the superscript. We measure the large-scale sparsity of the peak sets by the Barlow--Taylor macroscopic Hausdorff dimension \cite{BarlowTaylor1989,BarlowTaylor1992}.

The covering definition and its basic properties are recalled in Section~\ref{s2.1}. For a nonnegative random variable $Y$ with moments of all orders, we write
\[
 \kappa_n(Y)=(-1)^n\left.\frac{d^n}{d\theta^n}\log\Ee e^{-\theta Y}\right|_{\theta=0+},
 \qquad n\ge1,
\]
for its cumulants.

Our first main theorem establishes the existence of the exact tail rate and spatial maximum limit and computes the entire macroscopic spectrum. The constant $\rho$ is identified by the normalized cumulant limit below.

\begin{theorem}\label{t1.1}
The limit
\begin{equation}\label{e1.4}
 \rho:=\lim_{n\to\infty}
 \left(\frac{\kappa_n(u(1,0))}{n!}\right)^{1/n}
 \in[(4\pi)^{-1/2},(2\pi)^{-1/2}]
\end{equation}
exists. For every $q,t>0$,
\begin{equation}\label{e1.5}
 \lim_{y\to\infty}-\frac{\sqrt t}{y}
 \log\Pp\{u^{(q)}(t,0)>y\}=\rho^{-1}.
\end{equation}
For fixed $q,t>0$, almost surely,
\begin{equation}\label{e1.6}
 \lim_{R\to\infty}\frac{M_t^{(q)}(R)}{\sqrt t\log R}=\rho,
\end{equation}
and, simultaneously for all $a>0$,
\begin{equation}\label{e1.7}
 \DimH\cP_t^{(q)}(a)=(1-a/\rho)_+.
\end{equation}
Moreover, $\cP_t^{(q)}(a)$ is bounded for every $a>\rho$.
\end{theorem}

The same constant $\rho$ governs all three conclusions \eqref{e1.5}--\eqref{e1.7} for every positive constant initial density. Thus Theorem~\ref{t1.1} gives an exact limit for the spatial maximum and a spectrum describing the abundance of peaks below its critical height. It also gives the pointwise formulation. For fixed $q,t>0$, almost surely,
\begin{equation}\label{e1.8}
 \limsup_{x\to\infty}\frac{u^{(q)}(t,x)}{\sqrt t\log x}=\rho,
 \qquad
 \liminf_{x\to\infty}\frac{u^{(q)}(t,x)}{\sqrt t\log x}=0.
\end{equation}
The proof of \eqref{e1.8} is included in that of Theorem~\ref{t1.1}.

The constant $\rho$ also has an exponential-moment characterization and a deterministic PDE characterization:
\begin{equation}\label{e1.9}
 \rho^{-1}=\sup\{z\ge0:\Ee e^{zu(1,0)}<\infty\},
 \qquad \rho=T_*^{-1/2}.
\end{equation}
Here $T_*$ is the maximal existence time of the minimal nonnegative solution of
\[
 \partial_tW_1=\tfrac12\partial_{xx}W_1+\tfrac12W_1^2,
 \qquad W_1(0)=\delta_0,
\]
with the initial condition understood as a measure-valued trace. The first identity follows from the positive moment expansion in Section~\ref{s3}; the second is proved in Proposition~\ref{p4.2}. The endpoints in \eqref{e1.4} are approximately $0.282095$ and $0.398942$, and $2\pi\le T_*\le4\pi$.

For the critical gauge $g_t(x)=\rho\sqrt t\log x$, the spectrum becomes
\[
 \DimH\{x\ge e:u^{(q)}(t,x)\ge\gamma g_t(x)\}
 =(1-\gamma)_+,\qquad\gamma>0.
\]
The linear spectrum corresponds to the tail asymptotic
\[
 \Pp\{u^{(q)}(t,0)>\gamma g_t(R)\}=R^{-\gamma+o(1)}.
\]

\subsection{The critical level and the second-order envelope}
Having established the exact first-order laws in Theorem~\ref{t1.1}, we turn to the fluctuations around the leading height. Refinements of the Brownian law of the iterated logarithm give a classical example of such questions; see \cite[Theorem~1.2]{KLS2005}. Here we ask whether the super-Brownian density exceeds the critical height $\rho\sqrt{t}\log x$ at arbitrarily large $x$, and on what scale these excesses occur.

Theorem~\ref{t1.1} gives
\[
 \DimH\cP_t^{(q)}(\rho)=0,
\]
but a set of macroscopic dimension zero can be bounded or unbounded. Likewise, the maximum law only determines an error $o(\log R)$. It does not decide whether $u^{(q)}(t,x)\ge\rho\sqrt t\log x$ occurs at arbitrarily large $x$. Resolving this critical level requires information beyond the exponential tail rate.

Define
\begin{equation}\label{e1.10}
 H(s)=(s\log s)^{1/3}\quad(s\ge e),\qquad
 B_{q,t}=\rho(36\pi^2q^2)^{1/3}t^{1/6},
\end{equation}
and extend $H$ continuously and nonnegatively to $[0,e]$.

\begin{theorem}
\label{t1.2}
For every $q,t>0$,
\begin{equation}\label{e1.11}
 \log\Pp\{u^{(q)}(t,0)>y\}
 =-\frac{y}{\rho\sqrt t}
 +\left(\frac{36\pi^2q^2}{\rho}\right)^{1/3}t^{-1/2}H(y)
 +o(H(y)),\qquad y\to\infty.
\end{equation}
For each fixed $q,t>0$, almost surely,
\begin{align}
 \limsup_{x\to\infty}
 \frac{u^{(q)}(t,x)-\rho\sqrt t\log x}{H(\log x)}
 &=B_{q,t},\label{e1.12}\\
 \lim_{R\to\infty}
 \frac{M_t^{(q)}(R)-\rho\sqrt t\log R}{H(\log R)}
 &=B_{q,t}.\label{e1.13}
\end{align}
\end{theorem}

The coefficient $\rho\sqrt t$ is the same for every $q>0$, although $\Ee u^{(q)}(t,x)=q$. At the next order,
\[
 B_{q,t}=q^{2/3}B_{1,t}.
\]
Thus doubling the initial density doubles the mean density at every site, leaves the leading term of the maximum unchanged and multiplies the first correction by $2^{2/3}$. In particular, a threshold of the form $\rho\sqrt t\log R+bH(\log R)$ with $B_{q,t}<b<B_{2q,t}$ separates the two populations. Almost surely, for all sufficiently large $R$, the maximum stays below this threshold for initial density $q$ and exceeds it for initial density $2q$.

To see how these two scales arise, consider the cumulant generating function
\[
 \log\Ee e^{zu^{(q)}(t,0)}
 =\frac q{\sqrt t}C(z\sqrt t),
 \qquad 0\le z<(\rho\sqrt t)^{-1},
\]
where $C(z)=\log\Ee e^{zu(1,0)}$ for $0\le z<\rho^{-1}$. The location of its critical singularity is independent of $q$, whereas its amplitude is proportional to $q$. These two features determine the first- and second-order spatial constants, respectively.

The correction scale satisfies
\[
 \log\log R=o\bigl(H(\log R)\bigr),\qquad
 H(\log R)=o(\log R).
\]
It is therefore invisible in the first-order maximum and spectrum. In particular, for each fixed $q,t>0$, almost surely,
\begin{equation}\label{e1.14}
 \limsup_{x\to\infty}
 \frac{u^{(q)}(t,x)-\rho\sqrt t\log x}{\sqrt t\log\log x}
 =+\infty.
\end{equation}
Theorem~\ref{t1.2} gives the almost-sure two-term expansion
\[
 M_t^{(q)}(R)=\rho\sqrt t\log R+B_{q,t}H(\log R)
                 +o(H(\log R)).
\]
The positive coefficient resolves the critical-level question, as follows.

\begin{corollary}\label{c1.3}
For fixed $q,t>0$, the set $\cP_t^{(q)}(\rho)$ is almost surely unbounded with macroscopic dimension zero. More generally, put
\[
 \mathcal E_{q,t}(b)=\{x\ge e^e:u^{(q)}(t,x)\ge
 \rho\sqrt t\log x+bH(\log x)\},\qquad b\in\R.
\]
Almost surely, simultaneously for all $b\in\R$,
\[
 \DimH\mathcal E_{q,t}(b)=0,\qquad
 \mathcal E_{q,t}(b)\text{ is }
 \begin{cases}
 \text{unbounded},&b<B_{q,t},\\
 \text{bounded},&b>B_{q,t}.
 \end{cases}
\]
\end{corollary}

\subsection{Context and extensions}
The distinction between time growth and spatial growth is useful here. The mean density stays constant, $\Ee u(t,x)=1$. For each fixed integer $n\ge2$, the moment bound of \cite[Theorem~1.1]{HuWangXiaZheng2024} gives
\[
 1\le \Ee u(t,0)^n\le C^n\bigl(1+n!t^{(n-1)/2}\bigr),
 \qquad
 \lim_{t\to\infty}t^{-1}\log\Ee u(t,0)^n=0.
\]
Thus there is no exponential growth of these moments in time. At each fixed positive time, however, the spatial field has unbounded peaks, and their macroscopic dimension varies with the height threshold.

For stochastic heat equations with Lipschitz noise coefficients, Conus, Joseph, and Khoshnevisan \cite[Theorems~1.2--1.3]{ConusJosephKhoshnevisan2013} show that the spatial growth scale depends on the coefficient. For bounded initial data bounded away from zero, a bounded coefficient bounded away from zero gives a maximum of order $(\log R)^{1/2}$; for the parabolic Anderson model, the logarithm of the maximum has order $(\log R)^{2/3}$. Khoshnevisan, Kim, and Xiao \cite{KKX2017} prove macroscopic multifractality for the additive stochastic heat equation and the parabolic Anderson model.  In \eqref{e1.2}, the coefficient $\sqrt u$ is not Lipschitz at zero. Its branching structure makes the cumulants positive and links their critical singularity to exact tail and spatial-extreme constants.

For comparison, let $Z$ be the additive stochastic heat field with zero initial condition and let $h=\log V$, where $V$ solves the parabolic Anderson model with initial condition one. Then $h$ is the Cole--Hopf solution of the KPZ equation with flat initial data; see \cite[Section~7]{KKX2017}. In their respective critical gauges, \cite[Theorem~6.1 and Corollary~7.2]{KKX2017} and Theorem~\ref{t1.1} give
\[
 \begin{array}{c|c|c}
 \text{field }Y(t,x)&\text{critical gauge }g_t(x)
 &\DimH\{x\ge e^e:Y(t,x)\ge\gamma g_t(x)\}\\[1mm]\hline
 Z(t,x)&(t/\pi)^{1/4}\sqrt{2\log x}&(1-\gamma^2)_+\\[1mm]
 h(t,x)=\log V(t,x)\;\text{(KPZ)}&(9t/32)^{1/3}(\log x)^{2/3}&(1-\gamma^{3/2})_+\\[1mm]
 u^{(q)}(t,x)&\rho\sqrt t\log x&(1-\gamma)_+
 \end{array}
\]
The different spectra reflect the corresponding one-point tail costs.

Section~\ref{s6} shows that low-density regions occupy a positive spatial fraction and that the exact first-order results persist for bounded initial profiles bounded away from zero. For those profiles, the second-order comparison bounds depend on the lower and upper bounds of the initial density.

\subsection{Main ideas of the proofs}\label{s1.4}
The proof of Theorem~\ref{t1.1} constructs the first-order constant and establishes the tail, maximum, and spectrum from it. It uses the asymptotic growth of the pointwise cumulants. Put
\begin{equation}\label{e1.15}
 U_t=u(t,0),\qquad c_n=\frac{\kappa_n(U_1)}{n!},\qquad
 C(z)=\sum_{n\ge1}c_nz^n.
\end{equation}
The quadratic branching mechanism gives positive cumulant kernels, with
\[
 \frac{\kappa_n(u^{(q)}(t,0))}{n!}
 =q\,t^{(n-1)/2}c_n.
\]
Gaussian-mixture estimates for these kernels yield
\[
 c_{m+n}\ge\frac{(4\pi)^{-1/2}}{m+n-1}\,c_mc_n,
 \qquad m,n\ge1.
\]
Applying the de Bruijn--Erd\H{o}s nearly subadditive limit theorem \cite[Theorem~23]{deBruijnErdos1952} to $-\log c_n$ gives $c_n^{1/n}\to\rho$. Positivity in the moment--cumulant expansion then identifies the full moment limit. Kasahara's Tauberian theorem converts the moment growth limit into the exact exponential tail rate:
\begin{equation}\label{e1.16}
 \begin{aligned}
 c_n^{1/n}\longrightarrow\rho
 &\quad\Longrightarrow\quad
 \left(\frac{\Ee[u^{(q)}(t,0)^n]}{n!}\right)^{1/n}
       \longrightarrow\rho\sqrt t\\
 &\quad\Longrightarrow\quad
 -\frac1y\log\Pp\{u^{(q)}(t,0)>y\}
       \longrightarrow\frac1{\rho\sqrt t}.
 \end{aligned}
\end{equation}
At height $a\sqrt t\log R$, the one-point exceedance probability is $R^{-a/\rho+o(1)}$. A fine mesh and the spatial modulus give the maximum upper bound. For the lower bound, separated samples make the covariance error negligible while the sum of their exceedance probabilities diverges. Applying the same estimate in every block of length $R^\theta$, with $\theta>a/\rho$, gives the thickness needed for the dimension lower bound; a mesh count gives the upper bound. Section~\ref{s3} states the cumulant growth result and then completes the proof of Theorem~\ref{t1.1} before giving the kernel calculations.

Theorem~\ref{t1.1} is obtained by locating the critical point of $C$ through cumulant growth. To prove the second-order conclusions of Theorem~\ref{t1.2}, we then determine how $C$ diverges as that point is approached. The distinction matters because multiplying the cumulant generating function by $q$ leaves its convergence radius unchanged, but changes the amplitude of its singularity. The deterministic generating function of the cumulant kernels satisfies
\[
 \partial_tW_z=\tfrac12\partial_{xx}W_z+\tfrac12W_z^2,
 \qquad W_z(0)=z\delta_0,
 \qquad C(z)=\int_\R W_z(1,x)\,dx.
\]
Scaling gives $C(z)=z\int_\R W_1(z^2,y)\,dy$ and turns $z\uparrow\rho^{-1}$ into approach to the blow-up time $T_*=\rho^{-2}$. Applying the profile of Chabi--Souplet \cite[Theorem~2.1]{ChabiSouplet2025} and integrating it, with the exterior-mass estimate in Appendix~\ref{sC.2}, yields
\begin{equation}\label{e1.17}
 C(z)\sim\pi\sqrt8\,(1-\rho z)^{-1/2}
       \sqrt{\log\frac1{1-\rho z}},\qquad z\uparrow\rho^{-1}.
\end{equation}
Section~\ref{s4} proves this singularity with its constant.

The probabilistic step starts from the critical singularity of the one-point log moment generating function. For $Y=u^{(q)}(t,0)$, write $F(s)=\log\Ee e^{sY}$ and $r=(\rho\sqrt t)^{-1}$. The correction is
\[
 \Phi(y)=\inf_{0<h\le r/2}\{hy+F(r-h)\}.
\]
Optimizing the singularity with exponent $1/2$ and slowly varying factor $\sqrt{\log(1/h)}$ gives $\Phi(y)$ of order $(y\log y)^{1/3}$. Chernoff's inequality gives the corresponding tail upper bound. To obtain the matching lower bound, the negative log-Laplace equation makes the one-point Laplace exponent a complete Bernstein function. Finiteness of the exponential moments for every $s<r$ then implies that $v\mapsto e^{rv}\nu(v)$ is completely monotone, where $\nu$ is the one-point L\'evy density. Karamata's Tauberian theorem and the monotone density theorem determine the asymptotic form of this exponentially reweighted density, including its constant. A compound Poisson saddlepoint estimate \cite[Appendix~A.1, Proposition~A.1]{CohenMikosch2008} then gives the full tail expansion. Separated spatial samples and the modulus estimate turn the tail into the full second-order maximum limit.

The spatial transfer proposition in Section~\ref{s5.3} converts a matching one-point tail expansion into the pointwise upper envelope and full maximum limit for stationary associated fields. A fine mesh and the increment bound give the upper estimates. Separated samples and covariance decay ensure a high point in every sufficiently large annulus, giving both lower estimates.

Section~\ref{s2} collects the moment and spatial tools. Section~\ref{s3} deduces the first-order tail and spatial results from the cumulant and moment growth limits, then proves those limits from the kernel recursion. Section~\ref{s4} integrates a heat-equation blow-up profile to determine the critical singularity. Section~\ref{s5} obtains the precise one-point tail and the second-order spatial conclusions. Section~\ref{s6} treats low-density regions and uniformly positive bounded initial profiles. Appendices~\ref{sA}--\ref{sC} contain the pointwise cumulant justification, modulus calculations, and analytic estimates.

\section{Preliminaries}\label{s2}
The spatial proofs use two sampling estimates. For upper bounds, a modulus estimate controls the error between a peak and its nearest mesh point. For lower bounds, a covariance estimate controls the probability that no separated sample exceeds the threshold. We also recall the covering definition used to measure the size of the peak sets.

\subsection{Macroscopic Hausdorff dimension}\label{s2.1}
We use the positive-half-line version of \cite[Definitions~2.1--2.2]{KKX2017}. Put
\begin{align}\label{e2.1}
\cS_n=[e^{n-1},e^n), \quad n\ge1.
\end{align}
 For $E\subset[0,\infty)$ and $\gamma\ge0$, define
\begin{equation}\label{e2.2}
 \nu_\gamma^n(E)=\inf\left\{
 \sum_j\left(\frac{|I_j|}{e^n}\right)^\gamma:
 E\cap\cS_n\subset\bigcup_jI_j,\ |I_j|\ge1\right\},
\end{equation}
where the infimum is over finite interval covers, and set
\begin{equation}\label{e2.3}
 \DimH E=\inf\left\{\gamma\ge0:
 \sum_{n\ge1}\nu_\gamma^n(E)<\infty\right\}.
\end{equation}
Every $E\subset[0,\infty)$ satisfies $0\le\DimH E\le1$. Indeed, covering $\cS_n$ by at most $e^n+2$ intervals of length one gives
\[
 \nu_\gamma^n(E)\le(e^n+2)e^{-\gamma n},\qquad
 \sum_{n\ge1}\nu_\gamma^n(E)<\infty\quad(\gamma>1).
\]
Bounded sets have dimension zero, and bounded modifications do not change the dimension. A fixed dilation also preserves it by \cite[Lemma~2.4]{KKX2017}. The restriction $|I_j|\ge1$ retains the geometry at scales at least one.

\subsection{Moments, scaling, and spatial dependence}
Fix $t>0$ and put $\overline F_t(y)=\Pp\{u(t,0)>y\}$. The next bound supplies all finite moments needed to define cumulants and control spatial increments.
\begin{proposition}\label{p2.1}
For each $T>0$, there is $C_T<\infty$ such that
\begin{equation}\label{e2.4}
 \sup_{0\le s\le T}\sup_{x\in\R}\|u(s,x)\|_p\le C_Tp,
 \qquad p\ge2.
\end{equation}
\end{proposition}

\begin{proof}
By \cite[Theorem~1.1, (5)]{HuWangXiaZheng2024},
\[
 \Ee u(s,x)^n\le C^n\bigl(1+n!s^{(n-1)/2}\bigr),
 \qquad n\in\N,\ s\ge0,\ x\in\R.
\]
Taking $n=\lceil p\rceil$ and using $n!\le n^n$ gives
\[
 \|u(s,x)\|_p\le\|u(s,x)\|_n
 \le C\bigl(1+n\max\{1,\sqrt T\}\bigr)\le C_Tp,
 \qquad s\le T.
\]
\end{proof}

The constant-density scaling reduces the first-order spatial proof to $q=1$. Its stochastic change-of-variables proof is given in Appendix~\ref{sB}.

\begin{lemma}\label{l2.2}
For $q>0$, as continuous positive-time random fields,
\begin{equation}\label{e2.5}
 \{u^{(q)}(t,x):t>0,x\in\R\}
 \overset{\mathrm{law}}=
 \{q\,u(t/q^2,x/q):t>0,x\in\R\}.
\end{equation}
\end{lemma}

A random vector $Y$ is \emph{associated} if $\Cov(F(Y),G(Y))\ge0$ for all coordinatewise nondecreasing $F,G$ with $F(Y),G(Y)\in L^2$; a field is associated if every finite sampled vector is associated. Mueller--Pu~\cite[Theorems~1.1(1) and~1.2]{MuellerPu2025} prove spatial ergodicity and association for the nonnegative super-Brownian weak-solution law. Together with the explicit covariance below, association controls non-exceedance on separated samples.

\begin{proposition}\label{p2.3}
For each fixed $t>0$, $u(t,\cdot)$ is stationary, associated, and spatially ergodic. Moreover,
\begin{equation}\label{e2.6}
 \Cov(u(t,x),u(t,y))=\int_0^t p_{2s}(x-y)\,ds
 \le\sqrt{t/\pi}\,e^{-|x-y|^2/(4t)}.
\end{equation}
The same properties hold for $u^{(q)}(t,\cdot)$; its covariance is $q$ times the integral in \eqref{e2.6}.
\end{proposition}

\begin{proof}
Apply \cite[Theorems~1.1(1) and~1.2]{MuellerPu2025} with $\gamma=1/2$; both conclusions hold for every nonnegative weak solution in this case. Stationarity follows from translation invariance and uniqueness in law, and Lemma~\ref{l2.2} gives the assertions for $q>0$. Since $\Ee u^{(q)}(s,z)=q$, Walsh's covariance isometry and the heat-semigroup identity yield
\begin{align*}
 \Cov(u^{(q)}(t,x),u^{(q)}(t,y))
 &=q\int_0^t\int_\R p_{t-s}(x-z)p_{t-s}(y-z)\,dz\,ds\\
 &=q\int_0^t p_{2s}(x-y)\,ds
 \le q\sqrt{t/\pi}\,e^{-|x-y|^2/(4t)}.
\end{align*}
The required second moments follow from Proposition~\ref{p2.1} and scaling.
\end{proof}

\subsection{Separated samples and exceedances}\label{s2.3}
Mueller and Pu \cite{MuellerPu2025} establish association and spatial ergodicity for this nonnegative weak-solution law. Their Section~5 uses covariance estimates for associated samples to obtain spatial lower bounds under a small-interval probability assumption. We use their association theorem and retain a short product estimate with a fixed threshold margin, which needs no such anti-concentration assumption.

The next consequence of Newman's covariance comparison bounds joint non-exceedance by one-point tails and a covariance error. A Lipschitz cutoff introduces the threshold margin $w$ used in the spatial lower bounds.

For $z\ge0$ and $w>0$, define
\begin{equation}\label{e2.7}
 h_{z,w}(v)=\begin{cases}
 1,&v\le z,\\
 (z+w-v)/w,&z<v<z+w,\\
 0,&v\ge z+w.
 \end{cases}
\end{equation}

\begin{lemma}\label{l2.4}
Let $(Y_1,\ldots,Y_m)$ be associated and square-integrable. For $z_j\ge0$, $w>0$, and $h_j=h_{z_j,w}$,
\begin{equation}\label{e2.8}
 0\le\Ee\prod_{j=1}^m h_j(Y_j)-\prod_{j=1}^m\Ee h_j(Y_j)
 \le w^{-2}\sum_{i<j}\Cov(Y_i,Y_j).
\end{equation}
Consequently,
\begin{equation}\label{e2.9}
 \Pp\{Y_j\le z_j\text{ for all }j\le m\}
 \le\exp\left\{-\sum_{j=1}^m\Pp(Y_j>z_j+w)\right\}
       +w^{-2}\sum_{i<j}\Cov(Y_i,Y_j).
\end{equation}
\end{lemma}
\begin{proof}
Put $H_i=h_i(Y_i)$. For $2\le j\le m$, the functions $\prod_{i<j}h_i$ and $h_j$ are nonincreasing and have coordinatewise Lipschitz constants at most $w^{-1}$. Newman's covariance comparison \cite[Lemma~17]{DoukhanLouhichi1999}, with dominating linear functions $w^{-1}\sum_{i<j}Y_i$ and $w^{-1}Y_j$, gives
\[
 0\le\Cov\left(\prod_{i<j}H_i,H_j\right)
 \le w^{-2}\sum_{i<j}\Cov(Y_i,Y_j).
\]
Telescoping the product expectations therefore yields
\begin{align*}
 \Ee\prod_{i=1}^mH_i-\prod_{i=1}^m\Ee H_i
 &=\sum_{j=2}^m\Cov\left(\prod_{i<j}H_i,H_j\right)
                \prod_{k>j}\Ee H_k\\
 &\le w^{-2}\sum_{i<j}\Cov(Y_i,Y_j).
\end{align*}
All summands are nonnegative, proving \eqref{e2.8}. Since
\[
 \one_{\{Y_j\le z_j\ \forall j\}}\le\prod_jH_j,
 \qquad \Ee H_j\le1-\Pp(Y_j>z_j+w),
\]
the inequality $1-p\le e^{-p}$ gives \eqref{e2.9}.
\end{proof}

\begin{corollary}\label{c2.5}
Fix $t>0$. For any threshold $z\ge0$, buffer width $w>0$, and points $x_1<\cdots<x_m$ with adjacent spacing at least $D>0$,
\begin{equation}\label{e2.10}
 \Pp\{\max_{j\le m}u(t,x_j)\le z\}
 \le e^{-m\overline F_t(z+w)}+C_tw^{-2}m^2e^{-c_tD^2}.
\end{equation}
Here $\overline F_t(y)=\Pp\{u(t,0)>y\}$, and $C_t,c_t>0$ depend only on $t$.
\end{corollary}

\begin{proof}
For $i<j$, the spacing assumption gives $x_j-x_i\ge(j-i)D\ge D$. Thus \eqref{e2.6} yields
\[
 \sum_{i<j}\Cov(u(t,x_i),u(t,x_j))
 \le\frac{m(m-1)}2\sqrt{t/\pi}\,e^{-D^2/(4t)}.
\]
Use Lemma~\ref{l2.4} and stationarity, with $Y_j=u(t,x_j)$ and $z_j=z$.
\end{proof}

\subsection{From a spatial mesh to the continuous field}\label{s2.4}
For an upper bound, each high point must be detected by a nearby mesh point. The increment estimate in Lemma~\ref{lB.1}, followed by chaining, bounds the error uniformly over the growing observation interval. Appendix~\ref{sB} gives the proofs.

For an interval $I$ and $\delta>0$, write
\[
 \omega_u(I;\delta)
 =\sup_{\substack{x,y\in I\\|x-y|\le\delta}}
 |u(t,x)-u(t,y)|.
\]

\begin{lemma}\label{l2.6}
For fixed $t>0$, there are $A,C<\infty$ such that, for any interval $I$ of length $L\ge1$, $\delta\in(0,1]$, $r>0$, and $p\ge8$,
\begin{equation}\label{e2.11}
 \Pp\{\omega_u(I;\delta)>r\}
 \le C\left(1+\frac L\delta\right)
       \left(\frac{Ap\delta^{1/2}}r\right)^p.
\end{equation}
\end{lemma}

At first order an exponentially fine mesh has a summable error:

\begin{corollary}\label{c2.7}
Fix $\beta,\eps>0$ and put $R_n=e^n$, $\delta_n=e^{-\beta n}$, and $r_n=\eps\sqrt t\,n$. Then
\begin{equation}\label{e2.12}
 \sum_{n=8}^\infty
 \Pp\{\omega_u([-R_n-1,R_n+1];\delta_n)>r_n\}<\infty.
\end{equation}
\end{corollary}

\begin{proof}
Lemma~\ref{l2.6} with $p=n$ bounds the $n$th summand by
\[
 Ce^{(1+\beta)n}
 \bigl(C_{t,\eps}e^{-\beta n/2}\bigr)^n
 =\exp\{-\tfrac12\beta n^2+O(n)\}
 \le e^{-\beta n^2/4}
\]
for all sufficiently large $n$.
\end{proof}

By Lemma~\ref{l2.2}, these increment and modulus bounds hold for $u^{(q)}$ with constants depending on $q,t$. The chaining argument also applies to any continuous field satisfying $\|Y(x)-Y(y)\|_p\le Ap|x-y|^{1/2}$.

\section{Exact first-order tails and high peaks}\label{s3}
This section proves Theorem~\ref{t1.1}, establishing the exact first-order tail rate, spatial maximum limit, and dimension spectrum. We construct their common constant from the limiting exponential growth rate of the normalized cumulants. We state the growth theorem first and deduce the tail and spatial laws from it, then prove the growth theorem using Gaussian mixtures for the cumulant kernels.

\subsection{Pointwise cumulants and their growth rate}
For a real random variable $Y$ with moments of all orders, its cumulants are the coefficients in the formal exponential identity
\begin{equation}\label{e3.1}
 \sum_{n\ge0}\frac{\Ee Y^n}{n!}z^n
 =\exp\left\{\sum_{n\ge1}\frac{\kappa_n(Y)}{n!}z^n\right\}.
\end{equation}
As in Sugitani~\cite[(3.34)]{Sugitani1989}, ``formal'' means equality of coefficients at every finite order; no exponential moment is assumed.

Define nonnegative deterministic kernels by
\begin{align}
 v_1(t,x)&:=p_t(x),\label{e3.2}\\
 v_n(t,x)&:=\frac12\sum_{k=1}^{n-1}\int_0^t
 P_{t-s}\bigl(v_k(s,\cdot)v_{n-k}(s,\cdot)\bigr)(x)\,ds,
 \qquad n\ge2.\label{e3.3}
\end{align}
Applying Konno--Shiga's derivative recursion \cite[Lemma~2.1, (2.3)]{KonnoShiga1988} to smoothed point evaluations gives the following formula. The approximation is justified in Appendix~\ref{sA}.

\begin{proposition}\label{p3.1}
Set $c_n(t)=\int_\R v_n(t,y)\,dy$. Then $c_n(1)=c_n$, where $c_n$ is defined in \eqref{e1.15}, and for $q,t>0$, $x\in\R$, and $n\ge1$,
\begin{equation}\label{e3.4}
 \kappa_n(u^{(q)}(t,x))=q\,n!c_n(t).
\end{equation}
\end{proposition}

The proof of the following theorem is given in Section~\ref{s3.3}, where we represent the cumulant kernels as Gaussian mixtures. We first deduce the tail and spatial conclusions from its moment limit.

\begin{theorem}\label{t3.2}
The coefficients $c_n$ are positive, and
\begin{equation}\label{e3.5}
 \lim_{n\to\infty}c_n^{1/n}=\rho,
\end{equation}
where
\begin{equation}\label{e3.6}
 (4\pi)^{-1/2}\le\rho\le(2\pi)^{-1/2}.
\end{equation}
For every fixed $q,t>0$,
\begin{equation}\label{e3.7}
 \lim_{n\to\infty}\left(\frac{\Ee[u^{(q)}(t,0)^n]}{n!}\right)^{1/n}
 =\rho\sqrt t.
\end{equation}
\end{theorem}

\subsection{Proof of Theorem~\ref{t1.1}}\label{s3.2}
We now prove the first-order theorem from \eqref{e3.7}. Lemma~\ref{l3.3} gives the exact tail rate, and the spatial estimates in Section~\ref{s2} yield the maximum and spectrum.

\begin{lemma}\label{l3.3}
Let $Y\ge0$ have moments of all orders. If
\begin{equation}\label{e3.8}
 \lim_{n\to\infty}\left(\frac{\Ee Y^n}{n!}\right)^{1/n}
 =a\in(0,\infty),
\end{equation}
then
\begin{equation}\label{e3.9}
 \lim_{y\to\infty}-y^{-1}\log\Pp(Y>y)=a^{-1}.
\end{equation}
\end{lemma}
\begin{proof}
By Stirling's formula, \eqref{e3.8} is equivalent to
\begin{equation}\label{e3.10}
 \frac{(\Ee Y^n)^{1/n}}{n}\longrightarrow\frac ae.
\end{equation}
Apply \cite[Theorem~4]{Kasahara1978} to the restriction of the law of $Y$ to $(0,\infty)$, with $\phi(x)=x$, $\alpha=1$, and $A_1=A_2=a^{-1}$.
\end{proof}

\begin{proof}[Proof of Theorem~\ref{t1.1}]
Theorem~\ref{t3.2} gives the existence and bounds for $\rho$. Applying Lemma~\ref{l3.3} to \eqref{e3.7}, with $Y=u^{(q)}(t,0)$ and $a=\rho\sqrt t$, proves \eqref{e1.5}. We prove the spatial assertions first for $q=1$. The tail limit gives, for $0<\eta<\rho^{-1}$ and all sufficiently large $y$,
\begin{equation}\label{e3.11}
 e^{-(\rho^{-1}+\eta)y/\sqrt t}
 \le\overline F_t(y)
 \le e^{-(\rho^{-1}-\eta)y/\sqrt t}.
\end{equation}

\emph{Step 1. Spatial maximum.} Fix $0<a<\rho$. Choose $\eta,\eps>0$ sufficiently small that $(\rho^{-1}+\eta)(a+\eps)<1$, and then choose
\[
 0<\delta<1-(\rho^{-1}+\eta)(a+\eps).
\]
Set
\[
 c_1=1-\delta-(\rho^{-1}+\eta)(a+\eps)>0.
\]
For $D_n=e^{\delta n}$ and $m_n=\lfloor e^{(1-\delta)n}\rfloor$, the points $x_{n,j}=jD_n$, $1\le j\le m_n$, lie in $[0,e^n]$. Apply Corollary~\ref{c2.5} with $z=a\sqrt t\,n$ and $w=\eps\sqrt t\,n$. By \eqref{e3.11},
\begin{equation}\label{e3.12}
 \Pp\{M_t(e^n)\le a\sqrt t\,n\}
 \le e^{-ce^{c_1n}}
 +Cn^{-2}e^{2(1-\delta)n-c_te^{2\delta n}}.
\end{equation}
Indeed, the independent-product exponent is bounded below by
\[
 m_n\overline F_t((a+\eps)\sqrt t\,n)
 \ge c\exp\{[1-\delta-(\rho^{-1}+\eta)(a+\eps)]n\},
\]
and the covariance error is at most $Cm_n^2(\eps\sqrt t\,n)^{-2}\exp(-c_tD_n^2)$. The bound in \eqref{e3.12} is summable. Borel--Cantelli implies, for $e^n\le R<e^{n+1}$,
\[
 \frac{M_t(R)}{\sqrt t\log R}
 \ge\frac{M_t(e^n)}{\sqrt t(n+1)}
 >a\frac n{n+1}
 \quad\text{eventually, a.s.}
\]
Let $a\uparrow\rho$ through a countable sequence to conclude that almost surely,
\begin{equation*}
 \lim_{R\to\infty}\frac{M_t(R)}{\sqrt t\log R}\geq \rho.
\end{equation*}

For the upper bound, fix $a>\rho$ and choose $\eta,\eps,\beta>0$ with
\[
 \eta<\rho^{-1},\qquad
 (\rho^{-1}-\eta)(a-\eps)>1+\beta.
\]
Put $\delta_n=e^{-\beta n}$, $N_n=\lceil2e^n/\delta_n\rceil$, and divide $[-e^n,e^n]$ into $N_n$ equal subintervals. The set of their endpoints is the equally spaced grid
\[
 G_n=\left\{-e^n+j\frac{2e^n}{N_n}:0\le j\le N_n\right\}.
\]
The grid spacing is $2e^n/N_n\le\delta_n$, and $\#G_n=N_n+1\le Ce^{(1+\beta)n}$. Then
\[
 \Pp\{\max_{x\in G_n}u(t,x)>(a-\eps)\sqrt t\,n\}
 \le C e^{[1+\beta-(\rho^{-1}-\eta)(a-\eps)]n}.
\]
This is summable. On the probability-one event supplied by Corollary~\ref{c2.7}, every $x\in[-e^n,e^n]$ has a grid point $y$ with
\[
 |x-y|\le\delta_n,\qquad
 |u(t,x)-u(t,y)|\le\eps\sqrt t\,n
 \quad\text{for all sufficiently large }n.
\]
Thus the grid bound and Borel--Cantelli give
\[
 M_t(e^n)\le a\sqrt t\,n
 \quad\text{eventually, a.s.},\qquad
 \frac{M_t(R)}{\sqrt t\log R}\le a\frac n{n-1}
 \quad(e^{n-1}\le R<e^n).
\]
Let $a\downarrow\rho$ through a countable sequence  to conclude that almost surely,
\begin{equation*}
 \lim_{R\to\infty}\frac{M_t(R)}{\sqrt t\log R}\leq \rho, \quad \text{ and hence, } \quad \lim_{R\to\infty}\frac{M_t(R)}{\sqrt t\log R}= \rho,
\end{equation*}
as required.

\emph{Step 2. Macroscopic spectrum.} Fix $a>0$ and choose $\eta,\eps,\beta>0$ with $\eta<\rho^{-1}$ and $2\eps<a$. Construct $G_n$ by dividing $[e^{n-1}-1,e^n+1]$ into $\lceil(e^n-e^{n-1}+2)e^{\beta n}\rceil$ equal subintervals and taking all their endpoints. Its mesh is at most $e^{-\beta n}$ and its cardinality is at most $Ce^{(1+\beta)n}$. Set
\[
 N_n=\#\{y\in G_n:u(t,y)>(a-2\eps)\sqrt t\,n\}.
\]
By stationarity and \eqref{e3.11},
\begin{equation}\label{e3.13}
 \Ee N_n\le C e^{[1+\beta-(\rho^{-1}-\eta)(a-2\eps)]n}.
\end{equation}
Recall   $\cS_n=[e^{n-1},e^n)$ from \eqref{e2.1}. By Corollary~\ref{c2.7}, almost surely, for all sufficiently
large $n$, every $x\in\cS_n$ and a nearest grid point
$y\in G_n$ satisfy
\[
 |u(t,x)-u(t,y)|\le\eps\sqrt t\,n.
\]
If $x\in\cP_t(a)\cap\cS_n$, then
$u(t,x)\ge a\sqrt t\log x\ge a\sqrt t(n-1)$.
Consequently, for $n>a/\eps$,
\[
 u(t,y)
 \ge u(t,x)-\eps\sqrt t\,n
 \ge a\sqrt t(n-1)-\eps\sqrt t\,n
 >(a-2\eps)\sqrt t\,n.
\]
Thus intervals $[y-1,y+1]$ around the $N_n$ counted points cover $\cP_t(a)\cap\cS_n$, and
\begin{equation}\label{e3.14}
 \nu_\gamma^n(\cP_t(a))\le C_\gamma e^{-\gamma n}N_n
 \quad\text{eventually, a.s.}
\end{equation}
For $\gamma>\max\{0,1+\beta-(\rho^{-1}-\eta)(a-2\eps)\}$,
\[
 \sum_n\Ee[e^{-\gamma n}N_n]<\infty
 \quad\Longrightarrow\quad
 \sum_ne^{-\gamma n}N_n<\infty\quad\text{a.s.}
\]
Given $\gamma>(1-a/\rho)_+$, choose $\eta,\eps,\beta>0$ sufficiently small to satisfy the preceding strict inequality. Taking a countable sequence of such $\gamma$ decreasing to $(1-a/\rho)_+$ gives
\begin{equation}\label{e3.15}
 \DimH\cP_t(a)\le(1-a/\rho)_+.
\end{equation}
For $a>\rho$, choose the parameters so the exponent in \eqref{e3.13} is negative. Then $\sum_n\Pp(N_n\ge1)<\infty$, so $\cP_t(a)$ is bounded.

For the lower bound, take $0<a<\rho$ and $a/\rho<\theta<1$. Choose $\eta,\eps>0$ so that $(\rho^{-1}+\eta)(a+\eps)<\theta$, and then choose $0<\delta<\theta-(\rho^{-1}+\eta)(a+\eps)$. Set
\[
 c_2=\theta-\delta-(\rho^{-1}+\eta)(a+\eps)>0.
\]
Partition $\cS_n$ into successive intervals $Q_{n,j}$ of length $e^{\theta n}$, discarding the final incomplete interval. Then $J_n\asymp e^{(1-\theta)n}$. Each $Q_{n,j}$ contains $m_n\asymp e^{(\theta-\delta)n}$ points with spacing $D_n=e^{\delta n}$. Equations \eqref{e2.10} and \eqref{e3.11}, with $w=\eps\sqrt t\,n$, give
\begin{align}\label{e3.16}
 &\Pp\{\text{no sampled point in }Q_{n,j}
             \text{ exceeds }a\sqrt t\,n\}\notag\\
 &\qquad\le e^{-ce^{c_2n}}
       +Cn^{-2}e^{2(\theta-\delta)n-c_te^{2\delta n}}.
\end{align}
In fact, the two contributions after multiplication by $J_n$ are bounded by
\[
 C\exp\{(1-\theta)n-ce^{c_2n}\},\qquad
 Cn^{-2}\exp\{(1+\theta-2\delta)n-c_te^{2\delta n}\},
\]
whose sums over $n$ are finite. By the union bound and the preceding summability estimates,
\[
 \sum_n\Pp\left\{
   \text{some }Q_{n,j}\text{ contains no sampled point }x
   \text{ with }u(t,x)>a\sqrt t\,n
 \right\}<\infty.
\]
Hence Borel--Cantelli implies that, almost surely, for all
sufficiently large $n$ and every $1\le j\le J_n$, there is
a sampled point $x_{n,j}\in Q_{n,j}$ such that
\[
 u(t,x_{n,j})>a\sqrt t\,n
 \ge a\sqrt t\log x_{n,j},
\]
where the last inequality follows from
$x_{n,j}\in\cS_n\subset[e^{n-1},e^n]$.
Thus $x_{n,j}\in\cP_t(a)$, and every $Q_{n,j}$ meets
$\cP_t(a)$ for all sufficiently large $n$.

The blocks $Q_{n,j}$ are disjoint, lie in $\cS_n$, have length $e^{\theta n}$, and satisfy $J_n\asymp e^{(1-\theta)n}$. Their left endpoints therefore form a one-dimensional $\theta$-skeleton in the sense of \cite[Definition~4.2]{KKX2017}. The eventual intersection property makes $\cP_t(a)$ $\theta$-thick, so \cite[Proposition~4.4]{KKX2017} gives
\[
 \DimH\cP_t(a)\ge1-\theta.
\]
Let $\theta\downarrow a/\rho$ through a countable sequence. For $a\ge\rho$ the lower bound zero is automatic.

Intersect the probability-one events for rational $a>0$. For arbitrary $a>0$, use rational $a_1<a<a_2$ and
\[
 \cP_t(a_2)\subset\cP_t(a)\subset\cP_t(a_1),
 \qquad a_1\uparrow a,\quad a_2\downarrow a.
\]
This proves the spectrum simultaneously for all $a>0$. The same inclusions give simultaneous boundedness for $a>\rho$.

\emph{Step 3. Constant initial density $q>0$.} For $q>0$, Lemma~\ref{l2.2} gives, as functions of $R$,
\[
 M_t^{(q)}(R)\overset{\mathrm{law}}=qM_{t/q^2}(R/q),\qquad
 q\sqrt{t/q^2}=\sqrt t,\qquad
 \frac{\log(R/q)}{\log R}\longrightarrow1.
\]
Hence the maximum has the stated limit. Under $x=qy$, the peak threshold for $u(t/q^2,y)$ is
\[
 a\sqrt{t/q^2}(\log y+\log q).
\]
For every $0<\eps<a$ and all sufficiently large $y$,
\[
 (a-\eps)\log y\le a(\log y+\log q)
 \le(a+\eps)\log y.
\]
Writing $\cP_{t/q^2}(a\pm\eps)$ for the peak sets of the unit-density field, the corresponding inclusions, outside a bounded set, are
\[
 q\cP_{t/q^2}(a+\eps)
 \subset\cP_t^{(q)}(a)
 \subset q\cP_{t/q^2}(a-\eps)
\]
under the scaling realization. Macroscopic dimension is invariant under the fixed dilation $y\mapsto qy$ by \cite[Lemma~2.4]{KKX2017}. The spectrum now follows by letting $\eps\downarrow0$. For $a>\rho$, choose $a-\eps>\rho$ to obtain boundedness. Rational approximation preserves simultaneity in $a$.

\emph{Step 4. Pointwise formulation.} Fix $q,t>0$ on the event just constructed. Since $u^{(q)}(t,x)\le M_t^{(q)}(x)$ for $x>0$, \eqref{e1.6} gives the upper bound in \eqref{e1.8}. For every rational $a\in(0,\rho)$, the set $\cP_t^{(q)}(a)$ has positive macroscopic dimension and is therefore unbounded. Along points of this set the normalized density is at least $a$; letting $a\uparrow\rho$ proves the matching limsup lower bound. For the liminf, the mean identity $\Ee u^{(q)}(t,x)=q$ gives, for each $\varepsilon>0$,
\[
 \sum_{n\ge1}\Pp\left\{
 \frac{u^{(q)}(t,e^{n^2})}{\sqrt t\,n^2}>\varepsilon\right\}
 \le\frac{q}{\varepsilon\sqrt t}\sum_{n\ge1}\frac1{n^2}<\infty.
\]
Borel--Cantelli, applied for $\varepsilon=1/k$, $k\in\N$, implies that the normalized density tends to zero along $x=e^{n^2}$. Nonnegativity then proves the liminf assertion.
\end{proof}

\subsection{Proof of Theorem~\ref{t3.2}}\label{s3.3}
 
It remains to establish the cumulant and moment limits in Theorem~\ref{t3.2}, from which Section~\ref{s3.2} has deduced Theorem~\ref{t1.1}. 
\subsubsection*{Gaussian mixtures for the cumulant kernels}
The Gaussian-mixture representation below gives the overlap bounds needed to prove
\[
 c_{m+n}\ge\frac{c_mc_n}{(m+n-1)\sqrt{4\pi}},\qquad m,n\ge1.
\]
Taking negative logarithms will turn this inequality into the nearly subadditive bound used below; positivity of the cumulants will then transfer their growth limit to the moments.

The key special feature of the Brownian spatial motion is the identity
\begin{equation}\label{e3.17}
 p_r(x)p_q(x)
 =p_{r+q}(0)\,p_{rq/(r+q)}(x),
 \qquad r,q>0.
\end{equation}
Thus positive centered Gaussian mixtures are preserved by multiplication and by the heat semigroup.

\begin{lemma}\label{l3.4}
For every $n\geq1$, there exists a family of finite positive measures $(\nu_{n,t})_{t>0}$ on $(0,\infty)$, weakly measurable in the sense that
\[
 t\longmapsto\int_{(0,\infty)}\varphi(r)\,\nu_{n,t}(dr)
 \quad\text{is Borel measurable for every bounded continuous }\varphi,
\]
such that
\begin{equation}\label{e3.18}
 v_{n}(t,x)
 =\int_{(0,\infty)}p_r(x)\,\nu_{n,t}(dr),
\end{equation}
and
\begin{equation}\label{e3.19}
 \operatorname{supp}\nu_{n,t}
 \subset\left[\frac{t}{n},\,t\right].
\end{equation}
Moreover,
\begin{equation}\label{e3.20}
 \nu_{n,t}((0,\infty))=c_{n}(t),
\end{equation}
and
\begin{equation}\label{e3.21}
 c_{n}(t)
 \leq \frac{(2\pi)^{-(n-1)/2}}{\sqrt n}t^{(n-1)/2}.
\end{equation}
In particular, all kernels in \eqref{e3.3} are finite.
\end{lemma}

\begin{proof}
For $n=1$, take $\nu_{1,t}=\delta_{t}$. Inductively, for Borel $E\subset(0,\infty)$ define
\begin{align}
 \nu_{n,t}(E)
 :=\frac12\sum_{k=1}^{n-1}\int_0^t\iint
 &\one_E\left(t-s+\frac{rq}{r+q}\right)p_{r+q}(0)
 \notag\\[-1mm]
 &\times\nu_{k,s}(dr)
 \nu_{n-k,s}(dq)\,ds.\label{e3.22}
\end{align}
The right-hand side defines a positive measure, provisionally with possibly infinite mass. Inductively the measures form measurable measure kernels: $t\mapsto\nu_{n,t}(E)$ is Borel measurable for each Borel set $E$. Indeed, the integrand in \eqref{e3.22} is nonnegative and Borel measurable in $(t,s,r,q)$, so integration against the two preceding measure kernels and $ds$ preserves measurability. Approximating bounded continuous functions by measurable simple functions gives the stated weak measurability. Tonelli's theorem and \eqref{e3.17} give
\begin{align*}
 \int p_a(x)\,\nu_{n,t}(da) & =\frac12\sum_{k=1}^{n-1}\int_0^t\iint
 p_{r+q}(0)p_{t-s+rq/(r+q)}(x)
 \,\nu_{k,s}(dr)\nu_{n-k,s}(dq)\,ds\\
 & =\frac12\sum_{k=1}^{n-1}\int_0^t
 P_{t-s}\bigl(v_{k}(s)v_{n-k}(s)\bigr)(x)\,ds.
\end{align*}
This is \eqref{e3.18}; the following mass estimate proves that the measure and the displayed kernels are finite. For $k+\ell=n$, the induction hypothesis gives
\[
 \frac{s}{k}\le r\le s,\qquad
 \frac{s}{\ell}\le q\le s.
\]
Monotonicity of $rq/(r+q)$ in each variable implies
\begin{equation}\label{e3.23}
 \frac{s}{n}
 =\frac{(s/k)(s/\ell)}{s/k+s/\ell}
 \le\frac{rq}{r+q}\le\frac{s}{2}.
\end{equation}
Therefore
\begin{align*}
 t-s+\frac{rq}{r+q}
 &\ge t-s+\frac{s}{n}
 =\frac{t}{n}+\left(1-\frac1n\right)(t-s)
 \ge\frac{t}{n},\\
 t-s+\frac{rq}{r+q}
 &\le t-s+\frac{s}{2}\le t,
\end{align*}
which proves \eqref{e3.19}. Integrating the Gaussian mixture gives \eqref{e3.20}. Moreover,
\begin{align}
 \int_\R v_{k}(s,x)v_{\ell}(s,x)\,dx
 &=\iint p_{r+q}(0)\,
 \nu_{k,s}(dr)\nu_{\ell,s}(dq),\label{e3.24}
\end{align}
and $r+q\ge sn/(k\ell)$ yields
\begin{equation}\label{e3.25}
 \int_\R v_{k}(s,x)v_{\ell}(s,x)\,dx
 \le\frac1{\sqrt{2\pi}}\sqrt{\frac{k\ell}{ns}}\,
       c_{k}(s)c_{\ell}(s).
\end{equation}
By \eqref{e3.21} at orders below $n$, this bound is at most $(2\pi)^{-(n-1)/2}n^{-1/2}s^{(n-3)/2}$. Thus
\begin{align*}
 c_{n}(t)
 &\le\frac{n-1}{2}\frac{(2\pi)^{-(n-1)/2}}{\sqrt n}
       \int_0^t s^{(n-3)/2}\,ds\\
 &=\frac{(2\pi)^{-(n-1)/2}}{\sqrt n}t^{(n-1)/2}.
\end{align*}
This closes the induction, including finiteness.
\end{proof}

The recursion gives $v_{n}(t,x)>0$ and $c_{n}(t)>0$ for $t>0$. Moreover, the mixture support implies
\begin{equation}\label{e3.26}
 \|v_{n}(t,\cdot)\|_\infty
 \leq (2\pi)^{-n/2} t^{(n-2)/2},
\end{equation}
since $p_r(x)\le\frac1{\sqrt{2\pi}}\sqrt{n/t}$ on the mixture support.

\begin{lemma}\label{l3.5}
For every $a,t>0$, $x\in\R$, and $n\geq1$,
\begin{equation}\label{e3.27}
 v_n(at,\sqrt a\,x)
 =a^{(n-2)/2}v_n(t,x).
\end{equation}
Hence
\begin{equation}\label{e3.28}
 c_n(t)=t^{(n-1)/2}c_n,
 \qquad c_n=c_n(1).
\end{equation}
\end{lemma}

\begin{proof}
The case $n=1$ is heat-kernel scaling. Inductively, substitute $s=ar$, $y=\sqrt a\,z$ in \eqref{e3.3}. The resulting factor is
\[
 a^{-1/2}\cdot a^{1/2}\cdot a
 \cdot a^{(k-2)/2}a^{(n-k-2)/2}=a^{(n-2)/2},
\]
which proves \eqref{e3.27}. Integration gives
\[
 c_n(at)=\sqrt a\int_\R v_n(at,\sqrt a\,x)\,dx
        =a^{(n-1)/2}c_n(t).
\]
\end{proof}

\subsubsection*{From kernel estimates to the growth limit}
We first record how nonnegative cumulants determine exponential moments and transfer their coefficient growth to the moments.

\begin{lemma}[Nonnegative cumulants and exponential moments]\label{l3.6}
Let $Y\ge0$ have moments of all orders, and suppose that
\[
 a_n:=\frac{\kappa_n(Y)}{n!}\ge0,\qquad n\ge1.
\]
Then, for every $z\ge0$,
\[
 \Ee e^{zY}=\exp\left\{\sum_{n\ge1}a_nz^n\right\},
\]
where both sides may equal $+\infty$. If, in addition, $a_n^{1/n}\to a\in(0,\infty)$, then
\[
 \lim_{n\to\infty}\left(\frac{\Ee Y^n}{n!}\right)^{1/n}=a,
 \qquad
 \sup\{z\ge0:\Ee e^{zY}<\infty\}=a^{-1}.
\]
\end{lemma}
\begin{proof}
Put $m_n=\Ee Y^n/n!$ for $n\ge0$. For $N\ge1$, write
\[
 \exp\left\{\sum_{j=1}^Na_jz^j\right\}
 =\sum_{n\ge0}\alpha_{n,N}z^n,
 \qquad
 \exp\left\{\sum_{j>N}a_jz^j\right\}
 =\sum_{n\ge0}\beta_{n,N}z^n,
\]
where the second identity is formal. All coefficients are nonnegative, and $\beta_{0,N}=1$, while $\beta_{n,N}=0$ for $1\le n\le N$. The formal moment--cumulant identity \eqref{e3.1} gives
\[
 m_n=\sum_{k=0}^n\alpha_{n-k,N}\beta_{k,N}
 =\alpha_{n,N}+\sum_{k=N+1}^n\alpha_{n-k,N}\beta_{k,N},
\]
with an empty sum interpreted as zero. Hence
\[
 0\le\alpha_{n,N}\le m_n\quad(n\ge0),
 \qquad
 \alpha_{n,N}=m_n\quad(0\le n\le N).
\]
For every $z\ge0$, it follows that
\[
 \sum_{n=0}^Nm_nz^n
 \le\exp\left\{\sum_{j=1}^Na_jz^j\right\}
 \le\sum_{n=0}^\infty m_nz^n.
\]
By monotone convergence, the left side increases to $\Ee e^{zY}$ as $N\to\infty$, and the series on the right equals the same expectation, with $+\infty$ allowed. Passing to the limit proves the exponential-moment identity in the extended sense.

Now suppose $a_n^{1/n}\to a\in(0,\infty)$. For $0<z<a^{-1}$, the root test and the identity just proved give $\Ee e^{zY}<\infty$. The formal exponential has coefficient $m_n\ge a_n$, since its linear term contributes $a_n$ and all other contributions are nonnegative. Thus
\[
 a_n\le m_n\le z^{-n}\Ee e^{zY},
\]
and taking $n$th roots yields
\[
 a\le\liminf_{n\to\infty}m_n^{1/n}
 \le\limsup_{n\to\infty}m_n^{1/n}\le z^{-1}.
\]
Letting $z\uparrow a^{-1}$ proves the moment limit. The root test applied to $\sum_{n\ge0}m_nz^n=\Ee e^{zY}$ then gives the exponential-moment boundary.
\end{proof}

We use the nearly subadditive limit theorem of de Bruijn and Erd\H{o}s \cite[Theorem~23]{deBruijnErdos1952}. It states that if $\varphi:(0,\infty)\to(0,\infty)$ is nondecreasing,
\[
 \int_1^\infty\frac{\varphi(s)}{s^2}\,ds<\infty,
\]
and a real sequence $(b_n)_{n\ge1}$ satisfies
\[
 b_{m+n}\le b_m+b_n+\varphi(m+n),
 \qquad m,n\in\N,\quad n/2<m<2n,
\]
then $b_n/n$ converges to a limit in $[-\infty,\infty)$.

\begin{proof}[Proof of Theorem~\ref{t3.2}]
\emph{Step 1. The coefficient recursion.} Define
\begin{equation}\label{e3.29}
 q_n(x)=\frac{v_n(1,x)}{c_n},\qquad n\ge1.
\end{equation}
By Lemma~\ref{l3.4}, there is a probability measure $\mu_n$ on $[1/n,1]$ such that
\begin{equation}\label{e3.30}
 q_n(x)=\int_{[1/n,1]}p_r(x)\,\mu_n(dr).
\end{equation}
For $k,\ell\ge1$, the overlap integral satisfies
\begin{align*}
 I_{k,\ell}:=\int_\R q_k(x)q_\ell(x)\,dx
 =\iint p_{r+s}(0)\,\mu_k(dr)\mu_\ell(ds).
\end{align*}
Since $1/k+1/\ell\le r+s\le2$,
\begin{equation}\label{e3.31}
 (4\pi)^{-1/2}\le I_{k,\ell}
 \le\sqrt{\frac{k\ell}{2\pi(k+\ell)}}.
\end{equation}
For $k+\ell=n$, Lemma~\ref{l3.5} gives
\[
 \int_\R v_k(s,x)v_\ell(s,x)\,dx
 =s^{(n-3)/2}c_kc_\ell I_{k,\ell}.
\]
Integrating the kernel recursion \eqref{e3.3} therefore yields
\begin{align}\label{e3.32}
 c_n
 &=\frac12\sum_{k=1}^{n-1}c_kc_{n-k}I_{k,n-k}
                    \int_0^1s^{(n-3)/2}\,ds\notag\\
 &=\frac1{n-1}\sum_{k=1}^{n-1}I_{k,n-k}c_kc_{n-k},
 \qquad n\ge2.
\end{align}
Starting from $c_1=1$, induction using the lower overlap bound gives
\[
 c_n\ge\frac1{(n-1)\sqrt{4\pi}}
       \sum_{k=1}^{n-1}(4\pi)^{-(k-1)/2}(4\pi)^{-(n-k-1)/2}
 =(4\pi)^{-(n-1)/2}.
\]
Together with \eqref{e3.21} at $t=1$, this gives
\begin{equation}\label{e3.33}
 (4\pi)^{-(n-1)/2}\le c_n
 \le\frac{(2\pi)^{-(n-1)/2}}{\sqrt n}.
\end{equation}

\emph{Step 2. The cumulant limit.} Keeping the summand $k=m$ in \eqref{e3.32} at order $m+n$ gives
\begin{equation}\label{e3.34}
 c_{m+n}\ge\frac{I_{m,n}c_mc_n}{m+n-1}
 \ge\frac{c_mc_n}{(m+n-1)\sqrt{4\pi}},
 \qquad m,n\ge1.
\end{equation}
Set $b_n=-\log c_n$ and $\varphi(s)=\tfrac12\log(4\pi)+\log(1+s)$. Then
\[
 b_{m+n}\le b_m+b_n+\varphi(m+n),\qquad
 \int_1^\infty\frac{\varphi(s)}{s^2}\,ds
 =\tfrac12\log(4\pi)+2\log2<\infty.
\]
The nearly subadditive limit theorem of de Bruijn and Erd\H{o}s \cite[Theorem~23]{deBruijnErdos1952} gives convergence of $b_n/n$. The bounds \eqref{e3.33} imply
\[
 \frac{n-1}{2n}\log(2\pi)+\frac{\log n}{2n}
 \le\frac{b_n}{n}
 \le\frac{n-1}{2n}\log(4\pi).
\]
Hence the limit is finite, and $c_n^{1/n}\to\rho$ with \eqref{e3.6}.

\emph{Step 3. The moment limit.} Fix $q,t>0$ and put $Z=u^{(q)}(t,0)$. Proposition~\ref{p3.1} and Lemma~\ref{l3.5} give $\kappa_n(Z)/n!=q\,c_n(t)=q\,t^{(n-1)/2}c_n>0$. The cumulant limit therefore implies
\[
 \lim_{n\to\infty}\left(\frac{\kappa_n(Z)}{n!}\right)^{1/n}
 =\lim_{n\to\infty}\left(q\,t^{(n-1)/2}c_n\right)^{1/n}
 =\rho\sqrt t.
\]
Lemma~\ref{l3.6} now proves \eqref{e3.7} and gives
\begin{equation}\label{e3.35}
 \log\Ee e^{zZ}=q\sum_{n\ge1}c_n(t)z^n
 =\frac q{\sqrt t}C(z\sqrt t),
 \qquad 0\le z<(\rho\sqrt t)^{-1}.
\end{equation}
At $q=t=1$, Lemma~\ref{l3.6} gives the exponential-moment boundary in \eqref{e1.9}.
\end{proof}

\section{The critical cumulant singularity}\label{s4}
Section~\ref{s3} has established the exact first-order laws. To derive the second-order correction, we now determine the total mass of the cumulant equation near its blow-up time. A local profile describes the region around the blow-up point; a separate bound on the mass outside that region is needed to pass from the profile to an integral asymptotic. The second-order tail and spatial extremes depend on the resulting divergence of the cumulant generating function
\begin{equation}\label{e4.1}
 C(z)=\log\Ee e^{zu(1,0)}=\sum_{n\ge1}c_nz^n,
 \qquad 0\le z<R_*:=\rho^{-1}.
\end{equation}
To relate this scalar function to a closed evolution equation, retain the spatial variable in the cumulant kernels and set
\begin{equation}\label{e4.2}
 W_z(t,x)=\sum_{n\ge1}z^nv_n(t,x),\qquad z\ge0.
\end{equation}
\begin{theorem}\label{t4.1}
Let $\delta=1-\rho z$. As $z\uparrow R_*$,
\begin{equation}\label{e4.3}
 C(z)\sim\pi\sqrt8\,\delta^{-1/2}\sqrt{\log(1/\delta)}.
\end{equation}
For every $K<\infty$,
\begin{equation}\label{e4.4}
 \sup_{|\xi|\le K}\left|
 \delta W_z\left(1,\xi\sqrt{\delta\log(1/\delta)}\right)
 -\frac1{1+\xi^2/8}\right|\longrightarrow0.
\end{equation}
\end{theorem}

To prove the theorem, we identify $C$ with the spatial mass of $W_z$ and scale to $W_1$. We use the profile of Chabi--Souplet \cite[Theorem~2.1]{ChabiSouplet2025} near the blow-up point. The mass estimate away from that point allows us to integrate the profile and recover the coefficient in \eqref{e4.3}.

For $z\sqrt t<R_*$, convergence of this series is justified in Appendix~\ref{sC.1}. Tonelli's theorem and the kernel recursion give
\begin{align*}
 W_z(t)-zp_t
 &=\frac12\sum_{n\ge2}\sum_{k=1}^{n-1}z^n
       \int_0^tP_{t-s}(v_k(s)v_{n-k}(s))\,ds\\
 &=\frac12\int_0^tP_{t-s}
       \left(\sum_{k,\ell\ge1}z^{k+\ell}v_k(s)v_\ell(s)\right)ds\\
 &=\frac12\int_0^tP_{t-s}(W_z(s)^2)\,ds.
\end{align*}
Thus $W_z$ satisfies the mild equation associated with
\begin{equation}\label{e4.5}
 \partial_tW_z=\tfrac12\partial_{xx}W_z+\tfrac12W_z^2,
 \qquad W_z(0)=z\delta_0,
\end{equation}
where the initial condition is a measure-valued trace. Appendix~\ref{sC.1} proves positive-time classical regularity, the initial trace, and minimality among nonnegative mild solutions. For the constant initial density $q$, Proposition~\ref{p3.1}, Lemma~\ref{l3.6}, and Tonelli's theorem give
\[
 \log\Ee e^{zu^{(q)}(t,0)}=q\int_\R W_z(t,x)\,dx,
 \qquad z\sqrt t<R_*.
\]

\subsection{Scaling, blow-up time, and the PDE profile}\label{s4.1}
We use the scaling identity $z^nv_n(t,x)=z^2v_n(z^2t,zx)$ of Lemma~\ref{l3.5} for $z>0$. Summing and then integrating at time one yields
\begin{align}
 W_z(t,x)&=z^2W_1(z^2t,zx),\label{e4.6}\\
 C(z)&=\int_\R W_z(1,x)\,dx
      =z\int_\R W_1(z^2,y)\,dy,\qquad 0<z<R_*.
      \label{e4.7}
\end{align}
Thus $z\uparrow R_*$ corresponds to studying $W_1(t)$ as $t\uparrow R_*^2$. Let $T_*$ be the maximal existence time of the bounded positive-time continuation of $W_1$, as constructed in Lemma~\ref{lC.1}. The next proposition identifies $T_*$ and verifies the hypotheses needed to apply the blow-up profile of Chabi--Souplet.

\begin{proposition}\label{p4.2}
The solution $W_1$ of \eqref{e4.5} with initial measure $\delta_0$ has blow-up time
\begin{equation}\label{e4.8}
 T_*=R_*^2=\rho^{-2}.
\end{equation}
For every $0<t_0<T_*$, the function $W_1(t_0,\cdot)$ belongs to $L^1(\R)\cap C_0(\R)$, is strictly positive and even, and is strictly decreasing on $(0,\infty)$. The origin is its only blow-up point. As $(x,t)\to(0,T_*)$ with $t<T_*$,
\begin{equation}\label{e4.9}
 W_1(t,x)=(1+o(1))\,
 \frac{2}{T_*-t+x^2/(8|\log|x||)},
\end{equation}
where $x^2/|\log|x||$ is set equal to zero at $x=0$. Writing $\tau=T_*-t$, for every $K<\infty$,
\begin{equation}\label{e4.10}
 \sup_{|\xi|\le K}\left|
 \tau W_1(T_*-\tau,\xi\sqrt{\tau|\log\tau|})
 -\frac2{1+\xi^2/4}\right|\longrightarrow0.
\end{equation}
\end{proposition}

\begin{proof}
\emph{Step 1. The blow-up time and the positive-time data.} Lemma~\ref{lC.1} gives $T_*\ge R_*^2$. For the reverse inequality, use the Gaussian-mixture representation \eqref{e3.30} of $q_n=v_n(1,\cdot)/c_n$. Its mixing variances lie in $[1/n,1]$, so
\[
 q_n(0)\ge(2\pi)^{-1/2},\qquad
 v_n(t,0)=t^{(n-2)/2}c_nq_n(0),\qquad
 \liminf_{n\to\infty}v_n(t,0)^{1/n}\ge\rho\sqrt t.
\]
Consequently, $\sum_{n\ge1}v_n(t,0)=\infty$ for $t>R_*^2$. Every nonnegative mild solution of \eqref{e4.5} with initial measure $\delta_0$ dominates this series by the Picard comparison in Lemma~\ref{lC.1}. A finite continuation to such a time is therefore impossible. This proves \eqref{e4.8}; the blow-up alternative in Lemma~\ref{lC.1} gives $\|W_1(t)\|_\infty\to\infty$ as $t\uparrow T_*$. The bounds on $\rho$ yield $2\pi\le T_*\le4\pi$.

For $0<t_0<T_*$, set $\nu_{t_0}:=\sum_{n\ge1}\nu_{n,t_0}$. Summing the Gaussian mixtures gives
\[
 W_1(t_0,x)=\int_{(0,t_0]}p_r(x)\,\nu_{t_0}(dr),\qquad
 \nu_{t_0}((0,t_0])=t_0^{-1/2}C(\sqrt{t_0})<\infty.
\]
The measure is nonzero. Since $p_r(x)>p_r(y)$ for $0\le x<y$, its mixture is strictly decreasing on $(0,\infty)$, strictly positive, and even. Moreover, for $|x|\ge\sqrt{t_0}$ and $r\le t_0$, $p_r(x)\le p_{t_0}(x)$, and hence
\[
 0<W_1(t_0,x)\le\nu_{t_0}((0,t_0])p_{t_0}(x)\longrightarrow0.
\]
Boundedness and integrability follow from Lemma~\ref{lC.1}.

\emph{Step 2. Application of the PDE profile theorem.} Fix such a $t_0$ and set
\[
 V(s,x)=W_1(t_0+2s,x),\qquad S_*=(T_*-t_0)/2.
\]
Then $V_s=V_{xx}+V^2$, with bounded, positive, even, nonconstant initial data decreasing in $|x|$, and maximal existence time $S_*<\infty$. Thus \cite[Theorem~2.1 and Corollary~2.1(ii)]{ChabiSouplet2025} apply with $d=1$, $p=2<p_S=\infty$, $L\equiv1$, and $\Omega=\R$. In particular, zero is the only blow-up point. For the pure power nonlinearity, the function $G$ in \cite[Theorem~2.1]{ChabiSouplet2025} is $G(X)=\int_X^\infty v^{-2}\,dv=X^{-1}$, so its global profile reads
\[
 V(s,x)=(1+o(1))\left(S_*-s+\frac{x^2}{16|\log|x||}\right)^{-1}.
\]
Since $S_*-s=\tau/2$, this is \eqref{e4.9}. In \cite[Corollary~2.1(ii)]{ChabiSouplet2025}, substitute the profile variable $\xi\sqrt{2|\log\tau|/|\log(\tau/2)|}$ to obtain, uniformly for bounded $\xi$,
\[
 \tau W_1(T_*-\tau,\xi\sqrt{\tau|\log\tau|})
 =\frac{2+o(1)}{1+\frac{\xi^2}{4}
                  \frac{|\log\tau|}{|\log(\tau/2)|}}
 \longrightarrow\frac2{1+\xi^2/4}.
\]
This proves \eqref{e4.10}.
\end{proof}

\subsection{Integrating the profile and proving Theorem~\ref{t4.1}}\label{s4.2}
The PDE profile in Proposition~\ref{p4.2} has height of order $\tau^{-1}$ and width of order $\sqrt{\tau|\log\tau|}$. Its integral near the blow-up point gives the leading mass. The exterior-mass estimate in Appendix~\ref{sC.2} shows that the remaining spatial region contributes a lower-order term. Combining these estimates and using \eqref{e4.7} will determine the singularity of $C$ with its constant.

\begin{proof}[Proof of Theorem~\ref{t4.1}]
\emph{Step 1. The integrated profile.} Fix $t_1\in(0,T_*)$. Since zero is the only blow-up point and $W_1(t,\cdot)$ is even and decreasing on $(0,\infty)$, for each $\eta>0$,
\[
 \sup_{t_1\le t<T_*}\sup_{|x|\ge\eta/2}W_1(t,x)<\infty.
\]
Lemma~\ref{lC.2}, applied to $W_1$, therefore gives
\begin{equation}\label{e4.11}
 \sup_{t_1\le t<T_*}\int_{|x|\ge\eta}W_1(t,x)\,dx<\infty.
\end{equation}
This bound shows that the mass outside the blow-up region is negligible compared with the leading term.

Put $\tau=T_*-t$ and $L=|\log\tau|$. By \eqref{e4.9}, one can fix $0<\eta<1$ so that, for all sufficiently small $\tau$,
\[
 W_1(T_*-\tau,x)\le
 \frac{4}{\tau+x^2/(8|\log|x||)},\qquad |x|<\eta.
\]
After the change of variables $x=y\sqrt{\tau L}$, define
\[
 f_\tau(y)=\tau W_1(T_*-\tau,y\sqrt{\tau L})
                 \one_{\{|y|<\eta/\sqrt{\tau L}\}}.
\]
For $|y|\le1$ this function is at most four. For $|y|\ge1$ within its support, $|\log|x||\le L/2$, so
\[
 f_\tau(y)\le\frac4{1+y^2/4}.
\]
Thus $0\le f_\tau(y)\le16/(1+y^2)$ on $\R$. By \eqref{e4.10} and dominated convergence,
\begin{align*}
 \sqrt{\frac\tau L}\int_{|x|<\eta}W_1(T_*-\tau,x)\,dx
 &=\int_\R f_\tau(y)\,dy\\
 &\longrightarrow\int_\R\frac2{1+y^2/4}\,dy=4\pi.
\end{align*}
The complementary integral, multiplied by $\sqrt{\tau/L}$, tends to zero by \eqref{e4.11}. Consequently,
\begin{equation}\label{e4.12}
 \int_\R W_1(T_*-\tau,x)\,dx
 \sim4\pi\sqrt{\frac{|\log\tau|}{\tau}}.
\end{equation}

\emph{Step 2. Return to the critical cumulant parameter.} Write $z=\rho^{-1}(1-\delta)$ and, within this proof, put $L_\delta=\log(1/\delta)$. By \eqref{e4.8},
\[
 \tau_z=T_*-z^2=\rho^{-2}\delta(2-\delta),
 \qquad \frac{|\log\tau_z|}{L_\delta}\longrightarrow1.
\]
Equations \eqref{e4.7} and \eqref{e4.12} give
\begin{align*}
 C(z)&\sim4\pi z\sqrt{\frac{|\log\tau_z|}{\tau_z}}\\
 &=\frac{4\pi(1-\delta)}{\sqrt{\delta(2-\delta)}}
                   \sqrt{|\log\tau_z|}
 \sim\pi\sqrt8\,\delta^{-1/2}\sqrt{L_\delta}.
\end{align*}
This proves \eqref{e4.3}.

For the pointwise profile, uniformly for bounded $\xi$,
\[
 \frac{z\xi\sqrt{\delta L_\delta}}{\sqrt{\tau_z|\log\tau_z|}}
 \longrightarrow\frac\xi{\sqrt2},\qquad
 \frac{\delta z^2}{\tau_z}\longrightarrow\frac12.
\]
Applying \eqref{e4.10} in the scaling identity \eqref{e4.6} therefore yields
\begin{align*}
 \delta W_z(1,\xi\sqrt{\delta L_\delta})
 &=\frac{\delta z^2}{\tau_z}
   \left[\tau_zW_1(T_*-\tau_z,z\xi\sqrt{\delta L_\delta})\right]\\
 &\longrightarrow\frac12\frac2{1+(\xi/\sqrt2)^2/4}
 =\frac1{1+\xi^2/8}.
\end{align*}
The convergence is uniform on each compact $\xi$-interval, proving \eqref{e4.4}.
\end{proof}

\section{From the critical singularity to tails and spatial extremes}\label{s5}
This section refines the first-order laws proved in Section~\ref{s3} by proving Theorem~\ref{t1.2} and Corollary~\ref{c1.3}. Optimizing the critical singularity gives the second-order tail upper bound. For the matching lower bound, we first use complete monotonicity to recover the pointwise asymptotic of the exponentially reweighted L\'evy density from its Laplace transform (Proposition~\ref{p5.3}). Proposition~\ref{p5.4} derives the tail expansion from that density asymptotic. Finally, Proposition~\ref{p5.5} uses the matching tail expansion, covariance decay, and increment bounds to obtain the pointwise upper envelope and the full maximum limit.

\subsection{Optimizing the critical singularity}\label{s5.1}
Fix $q,t>0$, put $Z=u^{(q)}(t,0)$ and $F(s)=\log\Ee e^{sZ}$, and set
\[
 r=(\rho\sqrt t)^{-1},\qquad
 D_{q,t}=q\pi\sqrt8\,\rho^{-1/2}t^{-3/4}.
\]
By \eqref{e3.35} and Theorem~\ref{t4.1},
\begin{align}\label{e5.1}
 F(r-h)&=qt^{-1/2}C(\rho^{-1}-h\sqrt t)\notag\\
 &\sim D_{q,t}h^{-1/2}\sqrt{\log(1/h)},\qquad h\downarrow0.
\end{align}
Indeed, $1-\rho(\rho^{-1}-h\sqrt t)=\rho\sqrt t\,h$; the fixed factor $\rho\sqrt t$ changes the logarithm by a bounded additive term.

Chernoff's inequality gives $\log\Pp(Z>y)\le-(r-h)y+F(r-h)$. We therefore define
\begin{equation}\label{e5.2}
 \Phi(y)=\inf_{0<h\le r/2}\{hy+F(r-h)\},\qquad y\ge0.
\end{equation}
The following lemma gives the optimizing scale and a tail upper bound. The model-specific constant will be computed at the end of Section~\ref{s5.2}, after the matching lower bound has been established.

\begin{lemma}\label{l5.1}
Let $r>0$ and $Z\ge0$, let $F(s)=\log\Ee e^{sZ}<\infty$ for $0\le s<r$, and suppose that
\begin{equation}\label{e5.3}
 G(h):=F(r-h)\sim Dh^{-\alpha}L(1/h),\qquad h\downarrow0,
 \quad D,\alpha>0,
\end{equation}
where $L$ is measurable, eventually positive, and slowly varying: $L(av)/L(v)\to1$ as $v\to\infty$ for every $a>0$. Define $\Phi$ by \eqref{e5.2}. For all sufficiently large $y$, its minimizer $h_y$ is unique and satisfies $y=-G'(h_y)$. Moreover, $h_y\to0$ and
\begin{equation}\label{e5.4}
 yh_y\sim\alpha G(h_y),\qquad
 \Phi(y)\sim(\alpha+1)G(h_y),\qquad y\to\infty.
\end{equation}
The function $\Phi$ is eventually increasing and continuously differentiable, with $\Phi'(y)=h_y\to0$. It is regularly varying with index $\beta=\alpha/(\alpha+1)$, meaning $\Phi(ay)/\Phi(y)\to a^\beta$ for every $a>0$. Also, $\log y=o(\Phi(y))$ and $\Phi(y)=o(y)$ as $y\to\infty$. For every $y\ge0$,
\begin{equation}\label{e5.5}
 \log\Pp(Z>y)\le-ry+\Phi(y).
\end{equation}
\end{lemma}

\begin{proof}
The log moment generating function is smooth in the interior of its domain. Under the exponentially tilted probability measure
\[
 \frac{d\Pp_s}{d\Pp}=e^{sZ-F(s)},\qquad 0<s<r,
\]
its derivatives satisfy $F'(s)=\Ee_s Z>0$ and $F''(s)=\operatorname{Var}_{\Pp_s}(Z)>0$. Strict positivity follows because \eqref{e5.3} excludes a constant random variable. Thus $G'(h)=-F'(r-h)<0$ and $G''(h)=F''(r-h)>0$ for $0<h<r$. For fixed $a>1$ and sufficiently small $h$, convexity gives
\[
 \frac{G(h)-G(ah)}{(a-1)h}
 \le-G'(h)
 \le\frac{G(h/a)-G(h)}{(1-1/a)h}.
\]
Dividing by $G(h)/h$ yields
\[
 \frac{1-G(ah)/G(h)}{a-1}
 \le\frac{-hG'(h)}{G(h)}
 \le\frac{G(h/a)/G(h)-1}{1-1/a}.
\]
By \eqref{e5.3} and slow variation, $G(ah)/G(h)\to a^{-\alpha}$ and $G(h/a)/G(h)\to a^\alpha$ as $h\downarrow0$. Hence
\[
 \frac{1-a^{-\alpha}}{a-1}
 \le\liminf_{h\downarrow0}\frac{-hG'(h)}{G(h)}
 \le\limsup_{h\downarrow0}\frac{-hG'(h)}{G(h)}
 \le\frac{a^\alpha-1}{1-1/a}.
\]
Letting $a\downarrow1$, both outer terms converge to $\alpha$, so
\begin{equation}\label{e5.6}
 -hG'(h)\sim\alpha G(h),\qquad h\downarrow0.
\end{equation}
In particular, $-G'(h)\to\infty$ as $h\downarrow0$. For $y>-G'(r/2)$, the strictly increasing derivative $y+G'(h)$ changes sign exactly once on $(0,r/2)$, giving the unique minimizer $h_y$ with $y=-G'(h_y)$. This identity implies $h_y\to0$ as $y\to\infty$. Applying \eqref{e5.6} at $h=h_y$ gives $yh_y\sim\alpha G(h_y)$; adding $G(h_y)$ proves \eqref{e5.4}.

Again by \eqref{e5.6} and \eqref{e5.3},
\[
 f(x):=-G'(1/x)\sim\alpha D x^{\alpha+1}L(x),\qquad x\to\infty.
\]
Thus $f$ is strictly increasing and regularly varying with index $\alpha+1$. Since $f(1/h_y)=y$, the function $y\mapsto1/h_y$ is its inverse for sufficiently large $y$. The asymptotic inversion theorem \cite[Theorem~1.5.12]{BinghamGoldieTeugels1987} gives, for every fixed $a>0$,
\[
 \frac{h_{ay}}{h_y}\longrightarrow a^{-1/(\alpha+1)},\qquad y\to\infty.
\]
Since \eqref{e5.4} also gives $\Phi(y)\sim(1+1/\alpha)yh_y$, we obtain
\[
 \frac{\Phi(ay)}{\Phi(y)}
 \sim a\frac{h_{ay}}{h_y}
 \longrightarrow a^{\alpha/(\alpha+1)}.
\]
This proves regular variation of $\Phi$ with index $\beta=\alpha/(\alpha+1)$.

The implicit function theorem applies to $y+G'(h_y)=0$ because $G''(h_y)>0$. Differentiating the minimizing value therefore gives
\[
 \Phi'(y)=h_y+\bigl(y+G'(h_y)\bigr)h_y'=h_y>0.
\]
Moreover,
\[
 \frac{\Phi(y)}y\sim\left(1+\frac1\alpha\right)h_y\longrightarrow0.
\]
Since $\beta>0$, Potter's bounds \cite[Theorem~1.5.6]{BinghamGoldieTeugels1987} give $\Phi(y)\ge c y^{\beta/2}$ for some $c>0$ and all sufficiently large $y$. Consequently,
\[
 \frac{\log y}{\Phi(y)}\le\frac{\log y}{c y^{\beta/2}}\longrightarrow0.
\]
Finally, for $0<h\le r/2$, Chernoff's inequality gives
\[
 \log\Pp(Z>y)\le-(r-h)y+F(r-h)=-ry+hy+G(h).
\]
Taking the infimum over $h$ proves \eqref{e5.5}.
\end{proof}

\subsection{The one-point tail expansion}\label{s5.2}
We prove \eqref{e1.11}, the matching second-order expansion for the one-point tail. Lemma~\ref{l5.1} gives the upper bound by exponential optimization. For the lower bound we need more than the divergence rate of the cumulant generating function: we use complete monotonicity to obtain a pointwise asymptotic for the exponentially reweighted L\'evy density. Proposition~\ref{p5.4} then converts this density asymptotic into the tail expansion. We evaluate the correction for $u^{(q)}(t,0)$ at the end of the subsection.

Let $Z$ be a nonnegative infinitely divisible random variable whose L\'evy measure has density $\nu$. The L\'evy--Khintchine formula \cite[(1.4)]{PrivaultYang2013} gives
\begin{equation}\label{e5.7}
 -\log\Ee e^{-\lambda Z}
 =b\lambda+\int_0^\infty(1-e^{-\lambda v})\nu(v)\,dv,
 \qquad \lambda\ge0,
\end{equation}
where $b\ge0$ and $\int_0^\infty(1\wedge v)\nu(v)\,dv<\infty$.

Recall that a smooth function $m$ on $(0,\infty)$ is completely monotone if $(-1)^jm^{(j)}(v)\ge0$ for every integer $j\ge0$ and every $v>0$. To identify the L\'evy density, we use the property that the exponent is a complete Bernstein function. Such a function has the form
\[
 f(\lambda)=c+b\lambda+\int_0^\infty(1-e^{-\lambda v})m(v)\,dv,
 \qquad\lambda>0,
\]
where $c,b\ge0$, $m$ is completely monotone, and $\int_0^\infty(1\wedge v)m(v)\,dv<\infty$. If $f(\lambda)=-\log\Ee e^{-\lambda Z}$ for a nonnegative random variable $Z$, then $f(0+)=0$ and hence $c=0$. See \cite[Theorem~3.7]{DegondLiuPego2017} for this representation.

For the super-Brownian one-point law, we establish this property through the log-Laplace
functional of super-Brownian motion
\cite[(2.1)--(2.2)]{KonnoShiga1988}. For a nonnegative
$\phi\in C_c^\infty(\R)$ and constant initial density $q$,
\[
 -\log\Ee e^{-\lambda\langle X_t^{(q)},\phi\rangle}
 =q\int_\R V_\lambda(t,x)\,dx,
 \qquad \lambda\ge0,
\]
where $V_\lambda$ solves the absorption equation
\[
 \partial_t V_\lambda
 =\frac12\partial_{xx}V_\lambda-\frac12V_\lambda^2,
 \qquad V_\lambda(0,x)=\lambda\phi(x).
\]

If the diffusion term is omitted, the equation at each
spatial point reduces to
\[
 \dot w(s)=-\frac12w(s)^2,\qquad w(0)=a\ge0.
\]
Its solution at time $\Delta$ is
\[
 R_\Delta(a):=w(\Delta)=\frac{a}{1+\Delta a/2}.
\]
Writing $c=\Delta/2$, we have
\[
 R_\Delta(a)=\int_0^\infty(1-e^{-av})c^{-2}e^{-v/c}\,dv.
\]
The exponential density is completely monotone, so $R_\Delta$ is a complete Bernstein function. Composition with $R_\Delta$ preserves the complete Bernstein property in $\lambda$. Heat averaging preserves the same property by positive integration, provided the integral is finite. The next lemma combines these two operations through a splitting approximation; its analytic convergence is supplied by Lemma~\ref{lC.3}.

\begin{lemma}\label{l5.2}
For $q>0$ and $\phi\in C_c^\infty(\R)$, $\phi\ge0$, let $V_\lambda$ solve
\begin{equation}\label{e5.8}
 V_\lambda(t)=P_t(\lambda\phi)
 -\frac12\int_0^tP_{t-s}(V_\lambda(s)^2)\,ds.
\end{equation}
For every $t\ge0$ and $x\in\R$, $\lambda\mapsto V_\lambda(t,x)$ and $\lambda\mapsto q\int_\R V_\lambda(t,x)\,dx$ are complete Bernstein functions. Consequently,
\[
 \mathcal L_{q,t}(\lambda):=-\log\Ee e^{-\lambda u^{(q)}(t,0)}
\]
is a complete Bernstein function for every $q,t>0$.
\end{lemma}

\begin{proof}
For $\Delta>0$, define
\[
 R_\Delta(a)=\frac{a}{1+\Delta a/2},\qquad
 w_0(x,\lambda)=\lambda\phi(x),\qquad
 w_{j+1}(x,\lambda)=P_\Delta[R_\Delta(w_j(\cdot,\lambda))](x).
\]
Both $\lambda\mapsto\lambda\phi(x)$ and $a\mapsto R_\Delta(a)$ are complete Bernstein functions. Complete Bernstein functions form a convex cone and are closed under composition and finite pointwise limits \cite[Corollary~7.6]{SSV2010}. If $w_j(y,\cdot)$ is complete Bernstein for each $y$, then so is $\lambda\mapsto R_\Delta(w_j(y,\lambda))$. On each compact interval in $y$, the heat-kernel integral defining $w_{j+1}$ is a pointwise limit of positive weighted Riemann sums, since $w_j(\cdot,\lambda)$ is continuous for each $\lambda$. Since $R_\Delta(a)\le a$ and $P_\Delta$ preserves order, induction gives $0\le w_j(\cdot,\lambda)\le\lambda P_{j\Delta}\phi$ and $\int_\R w_j(x,\lambda)\,dx\le\lambda\|\phi\|_1$. Letting the intervals increase to $\R$ gives $w_{j+1}(x,\cdot)$ as a finite pointwise limit, using $0\le w_{j+1}(\cdot,\lambda)\le\lambda P_{(j+1)\Delta}\phi$. This proves the assertion for all $j$ by induction. The same argument with ordinary spatial integrals shows that $\lambda\mapsto\int_\R w_j(x,\lambda)\,dx$ is complete Bernstein. For $t>0$ and $\Delta=t/n$, Lemma~\ref{lC.3} gives
\[
 \|w_n(\cdot,\lambda)-V_\lambda(t)\|_1
 +\|w_n(\cdot,\lambda)-V_\lambda(t)\|_\infty\longrightarrow0.
\]
Closure under finite pointwise limits proves both assertions for $V_\lambda$ when $t>0$; the case $t=0$ follows directly from $V_\lambda(0,x)=\lambda\phi(x)$. The spatial integral is finite since $0\le V_\lambda(t)\le\lambda P_t\phi$.

Choose $\phi\in C_c^\infty(\R)$ with $\phi\ge0$ and
$\int_\R\phi=1$, and set
$\phi_\varepsilon(x)=\varepsilon^{-1}\phi(x/\varepsilon)$.
Since $X_t^{(q)}$ has the continuous density
$u^{(q)}(t,\cdot)$, almost surely, we have as $\eps \downarrow 0$,
\[
 \langle X_t^{(q)},\phi_\varepsilon\rangle
 =\int_\R u^{(q)}(t,x)\phi_\varepsilon(x)\,dx
 \longrightarrow u^{(q)}(t,0).
\]
For each fixed $\lambda\ge0$, bounded convergence gives
\[
 \Ee e^{-\lambda\langle X_t^{(q)},\phi_\varepsilon\rangle}
 \longrightarrow
 \Ee e^{-\lambda u^{(q)}(t,0)}>0.
\]
Taking negative logarithms, we obtain
\[
 -\log\Ee e^{-\lambda\langle X_t^{(q)},\phi_\varepsilon\rangle}
 \longrightarrow
 -\log\Ee e^{-\lambda u^{(q)}(t,0)}
 =\mathcal L_{q,t}(\lambda).
\]
For every $\varepsilon>0$, the function on the left is
complete Bernstein by the log-Laplace identity and the
spatial-integral assertion proved above, applied to
$\phi_\varepsilon$. Since complete Bernstein functions
are closed under finite pointwise limits,
$\mathcal L_{q,t}$ is also a complete Bernstein function.
\end{proof}

\begin{proposition}\label{p5.3}
For $q,t>0$, the law of $u^{(q)}(t,0)$ has representation \eqref{e5.7} with a completely monotone L\'evy density $\nu_{q,t}$. Set
\[
 r_t=(\rho\sqrt t)^{-1},\qquad a_{q,t}(v)=e^{r_tv}\nu_{q,t}(v).
\]
Then $a_{q,t}$ is also completely monotone and satisfies
\begin{equation}\label{e5.9}
 a_{q,t}(v)
 \sim q\sqrt{8\pi}\,\rho^{-1/2}t^{-3/4}
              v^{-1/2}\sqrt{\log v},\qquad v\to\infty.
\end{equation}
\end{proposition}

\begin{proof}
\emph{Step 1. The L\'evy density of the one-point law.}
Fix $q,t>0$ and write $Z=u^{(q)}(t,0)$ and $r=r_t$. By Lemma~\ref{l5.2}, $\mathcal L_{q,t}$ is a complete Bernstein function. Its integral representation therefore has the form
\[
 \mathcal L_{q,t}(\lambda)
 =c+b\lambda+\int_0^\infty(1-e^{-\lambda v})m(v)\,dv,
 \qquad \lambda>0,
\]
where $c,b\ge0$, $m$ is completely monotone, and $\int_0^\infty(1\wedge v)m(v)\,dv<\infty$. As $\lambda\downarrow0$, bounded convergence gives $\Ee e^{-\lambda Z}\to1$, so $\mathcal L_{q,t}(\lambda)\to0$. For $0<\lambda\le1$ the integrand is bounded by $(1\wedge v)m(v)$. Dominated convergence thus gives $\mathcal L_{q,t}(\lambda)\to c$, and hence $c=0$. The converse in the L\'evy--Khintchine characterization \cite[(1.4)]{PrivaultYang2013} now shows that $Z$ is infinitely divisible with L\'evy measure $m(v)\,dv$. Taking $\nu_{q,t}=m$ gives \eqref{e5.7}, also at $\lambda=0$.

\emph{Step 2. Complete monotonicity after exponential reweighting.}
By Bernstein's theorem \cite[Theorem~1.4]{SSV2010}, complete monotonicity of $\nu_{q,t}$ gives a positive measure $\tau$ on $[0,\infty)$ such that
\[
 \nu_{q,t}(v)=\int_{[0,\infty)}e^{-sv}\,\tau(ds),\qquad v>0.
\]
For each $0<s_0<r$, the exponential moment $\Ee e^{s_0Z}$ is finite by \eqref{e3.35}. It follows from \cite[Theorem~25.17(ii)]{Sato1999} that $\int_1^\infty e^{s_0v}\nu_{q,t}(v)\,dv<\infty$. If $\tau([0,a])>0$ for some $0\le a<r$, choose $a<s_0<r$. Then
\[
 \int_1^\infty e^{s_0v}\nu_{q,t}(v)\,dv
 \ge \tau([0,a])\int_1^\infty e^{(s_0-a)v}\,dv
 =\infty,
\]
a contradiction. Since $[0,r)$ is a countable increasing union of intervals $[0,a]$ with $a<r$, we have $\tau([0,r))=0$. It follows that
\[
 a_{q,t}(v)=\int_{[r,\infty)}e^{-(s-r)v}\,\tau(ds),\qquad v>0.
\]
This is the Laplace transform of the positive measure obtained by shifting $\tau$ by $-r$. It is finite for each $v>0$ because $a_{q,t}(v)=e^{rv}\nu_{q,t}(v)$. Bernstein's theorem gives complete monotonicity, and in particular $a_{q,t}$ is nonincreasing.

\emph{Step 3. Asymptotics of the reweighted density.}
Since $F(s)=\log\Ee e^{s u^{(q)}(t,0)}<\infty$ for $0\le s<r$ by \eqref{e3.35}, the L\'evy--Khintchine formula for exponential moments \cite[Theorem~25.17(iii)]{Sato1999} gives
\[
 F(r-h)=b(r-h)+\int_0^\infty
 (e^{(r-h)v}-1)\nu_{q,t}(v)\,dv,
 \qquad 0<h\le r/2.
\]
Splitting the integral at $v=1$ and using $a_{q,t}(v)=e^{rv}\nu_{q,t}(v)$, we obtain
\begin{align*}
 F(r-h)
 &=\int_1^\infty e^{-hv}a_{q,t}(v)\,dv+b(r-h)\\
 &\quad+\int_0^1(e^{(r-h)v}-1)\nu_{q,t}(v)\,dv
       -\int_1^\infty\nu_{q,t}(v)\,dv.
\end{align*}
The terms outside the first integral are uniformly bounded for $0<h\le r/2$, since
\[
\begin{aligned}
 &\left|b(r-h)+\int_0^1(e^{(r-h)v}-1)\nu_{q,t}(v)\,dv
       -\int_1^\infty\nu_{q,t}(v)\,dv\right|\\
 &\qquad\le br+re^r\int_0^1v\nu_{q,t}(v)\,dv
       +\int_1^\infty\nu_{q,t}(v)\,dv<\infty.
\end{aligned}
\]
Here we used $0\le e^{(r-h)v}-1\le re^r v$ for $0<v<1$ and the L\'evy measure condition in \eqref{e5.7}. Consequently,
\[
 F(r-h)=\int_1^\infty e^{-hv}a_{q,t}(v)\,dv+O(1),
 \qquad h\downarrow0.
\]
By \eqref{e5.1}, $F(r-h)\sim D_{q,t}h^{-1/2}\sqrt{\log(1/h)}$, and the right-hand side diverges as $h\downarrow0$. Thus the bounded remainder does not affect the leading term, and
\[
 \int_1^\infty e^{-hv}a_{q,t}(v)\,dv
 \sim D_{q,t}h^{-1/2}\sqrt{\log(1/h)},\qquad h\downarrow0.
\]
Extend $A(v)=\int_1^v a_{q,t}(w)\,dw$ by zero for $0\le v\le1$. Then $A$ is nondecreasing and the preceding integral is its Laplace--Stieltjes transform. Since $\sqrt{\log v}$ is slowly varying at infinity, Karamata's Tauberian theorem \cite[Theorem~1.7.1]{BinghamGoldieTeugels1987} first determines the cumulative integral:
\[
 A(v)
 \sim\frac{D_{q,t}}{\Gamma(3/2)}v^{1/2}\sqrt{\log v},
 \qquad v\to\infty.
\]
Since $a_{q,t}$ is nonincreasing on $[1,\infty)$ and $A$ is regularly varying with index $1/2$, the monotone density theorem \cite[Theorem~1.7.2]{BinghamGoldieTeugels1987} then yields
\begin{align*}
 a_{q,t}(v)&\sim\frac{A(v)}{2v}
 \sim\frac{D_{q,t}}{2\Gamma(3/2)}v^{-1/2}\sqrt{\log v}\\
 &=\frac{D_{q,t}}{\Gamma(1/2)}v^{-1/2}\sqrt{\log v}
 =q\sqrt{8\pi}\,\rho^{-1/2}t^{-3/4}v^{-1/2}\sqrt{\log v}.
\end{align*}
This proves \eqref{e5.9}.
\end{proof}

We now use the asymptotic form of $e^{rv}\nu(v)$ to obtain the tail lower bound. Jumps above a fixed cutoff form a compound Poisson variable; the remaining bounded jumps change the log moment generating function by only $O(1)$ near the critical point. We use the following tail implication.

\begin{proposition}
\label{p5.4}
Suppose that \eqref{e5.7} holds and that, for some $r,D,\alpha>0$ and a measurable, eventually positive slowly varying function $L$,
\begin{equation}\label{e5.10}
 e^{rv}\nu(v)\sim\frac{D}{\Gamma(\alpha)}
 v^{\alpha-1}L(v),\qquad v\to\infty.
\end{equation}
Then \eqref{e5.3} holds and, with $\Phi$ defined by \eqref{e5.2},
\begin{equation}\label{e5.11}
 \log\Pp(Z>y)=-ry+\Phi(y)+o(\Phi(y)),\qquad y\to\infty.
\end{equation}
\end{proposition}

\begin{proof}
\emph{Step 1. The critical singularity and tail upper bound.} Our first task is to deduce \eqref{e5.3} from the L\'evy-density asymptotic \eqref{e5.10}.
Write $a(v)=e^{rv}\nu(v)$. By \eqref{e5.10}, exponential decay dominates the regularly varying factor, so, for every $0\le s<r$,
\[
 \int_1^\infty e^{sv}\nu(v)\,dv
 =\int_1^\infty e^{-(r-s)v}a(v)\,dv<\infty.
\]
Thus \cite[Theorem~25.17(ii)]{Sato1999} gives $F(s)<\infty$ for $0\le s<r$. The exponential-moment formula \cite[Theorem~25.17(iii)]{Sato1999} yields, for $0<h\le r/2$,
\begin{align*}
 F(r-h)
 &=b(r-h)+\int_0^\infty(e^{(r-h)v}-1)\nu(v)\,dv\\
 &=\int_1^\infty e^{-hv}a(v)\,dv+b(r-h)
   +\int_0^1(e^{(r-h)v}-1)\nu(v)\,dv
   -\int_1^\infty\nu(v)\,dv.
\end{align*}
The terms outside the first integral are uniformly bounded, since
\[
 \left|F(r-h)-\int_1^\infty e^{-hv}a(v)\,dv\right|
 \le br+re^r\int_0^1v\nu(v)\,dv
       +\int_1^\infty\nu(v)\,dv<\infty.
\]
For $j=0,1,2$ and any sufficiently large fixed $A\ge1$, define $U_j(x)=\int_A^x v^ja(v)\,dv$ for $x>A$, and set $U_j(x)=0$ for $x\le A$. The integrands are eventually locally bounded by \eqref{e5.10} and Potter's bounds. Since $v^ja(v)$ varies regularly with index $\alpha+j-1>-1$, Karamata's integration theorem \cite[Theorem~1.5.11]{BinghamGoldieTeugels1987} gives
\[
 U_j(x)\sim \frac{D}{(\alpha+j)\Gamma(\alpha)}x^{\alpha+j}L(x).
\]
Each $U_j$ is nondecreasing and continuous. Applying the Laplace--Stieltjes form of Karamata's theorem \cite[Theorem~1.7.1]{BinghamGoldieTeugels1987} and using $\Gamma(1+\alpha+j)=(\alpha+j)\Gamma(\alpha+j)$ yields
\[
 \int_A^\infty e^{-hv}v^ja(v)\,dv
 \sim D\frac{\Gamma(\alpha+j)}{\Gamma(\alpha)}h^{-\alpha-j}L(1/h),
 \qquad h\downarrow0.
\]
For $j=0$, the integral over $[1,A]$ is bounded uniformly in $h$ by $e^{rA}\int_1^A\nu(v)\,dv$. Thus
\[
 F(r-h)=\int_1^\infty e^{-hv}a(v)\,dv+O(1)
 \sim Dh^{-\alpha}L(1/h),\qquad h\downarrow0.
\]
This proves \eqref{e5.3}. Lemma~\ref{l5.1}, through \eqref{e5.5}, then gives
\[
 \log\Pp(Z>y)\le-ry+\Phi(y).
\]

\emph{Step 2. Separating the large jumps.} To prove the tail lower bound, we retain only jumps larger than a fixed cutoff. Let $N(dv)$ be a Poisson random measure on $(0,\infty)$ with intensity $\nu(v)\,dv$. The Poisson exponential formula and \eqref{e5.7} allow us to realize $Z$ as
\[
 Z=b+\int_{(0,\infty)}v\,N(dv).
\]
For a sufficiently large fixed $A$, split this representation into
\[
 S_A=\int_{(A,\infty)}v\,N(dv),\qquad
 R_A=b+\int_{(0,A]}v\,N(dv),\qquad Z=S_A+R_A.
\]
The restrictions of $N$ to these disjoint intervals are independent, so $S_A$ and $R_A$ are independent. Since
\[
 \lambda_A:=\int_A^\infty\nu(v)\,dv<\infty,
\]
there are only finitely many jumps larger than $A$, and $S_A$ is a compound Poisson sum:
\[
 S_A=\sum_{i=1}^{N_A}J_{A,i},\qquad
 N_A\sim\operatorname{Poisson}(\lambda_A).
\]
Here the jump sizes $J_{A,i}$ are independent and identically distributed, independent of $N_A$, with density
\[
 f_A(v)=\lambda_A^{-1}\nu(v)\one_{\{v>A\}}.
\]
The component $R_A$ contains the drift and the jumps of size at most $A$. It is finite almost surely, since
\[
 \Ee[R_A-b]=\int_0^A v\nu(v)\,dv<\infty.
\]
By \eqref{e5.10}, $f_A$ has gamma-like form $e^{-rv}v^{\alpha-1}\ell_A(v)$, where $\ell_A(v)=e^{rv}v^{1-\alpha}f_A(v)$ for $v>A$. This function is slowly varying since $\ell_A(v)\sim D L(v)/(\lambda_A\Gamma(\alpha))$. For sufficiently large $A$, Potter's bounds and exponential decay make $f_A$ bounded; since it is a probability density, it belongs to $L^p$ for $1<p<2$. Let $J_A$ denote a single jump size with density $f_A$. Then
\[
 \Ee[J_Ae^{rJ_A}]
 =\lambda_A^{-1}\int_A^\infty v e^{rv}\nu(v)\,dv
 =\infty,
\]
by \eqref{e5.10}, since $v e^{rv}\nu(v)\sim Dv^\alpha L(v)/\Gamma(\alpha)$ and $\alpha>0$.

\emph{Step 3. The saddlepoint lower bound.} Put
\[
 F_A(s)=\log\Ee e^{sS_A},\qquad \Phi_A(y)=\inf_{0<h\le r/2}\{hy+F_A(r-h)\}.
\]
For $0\le s\le r$, the contribution of $R_A$ to the log moment generating function satisfies
\[
 0\le\log\Ee e^{sR_A}
 =bs+\int_0^A(e^{sv}-1)\nu(v)\,dv
 \le br+re^{rA}\int_0^A v\nu(v)\,dv=:C_A<\infty.
\]
Independence gives $F(s)=F_A(s)+\log\Ee e^{sR_A}$ for $0\le s<r$, and therefore $0\le\Phi(y)-\Phi_A(y)\le C_A$. Since $F_A'(\theta)=\lambda_A\Ee[J_Ae^{\theta J_A}]$ is continuous and strictly increasing on $(0,r)$ and tends to infinity by monotone convergence, the equation $F_A'(\theta_y)=y$ has a unique solution there for all large $y$. These solutions satisfy $\theta_y\uparrow r$, so eventually $r/2<\theta_y<r$ and $h=r-\theta_y$ attains the infimum defining $\Phi_A(y)$. Cohen--Mikosch \cite[Appendix~A.1, Proposition~A.1]{CohenMikosch2008} give the following compound Poisson tail asymptotic as the saddlepoint $\theta_y$ approaches the critical parameter $r$
\[
 \Pp(S_A>y)\sim
 \frac{\exp\{F_A(\theta_y)-\theta_y y\}}
 {\theta_y\sqrt{2\pi F_A''(\theta_y)}},\qquad y\to\infty.
\]
For $j=1,2$, differentiation of the compound Poisson exponent gives
\[
 F_A^{(j)}(r-h)=\int_A^\infty v^j e^{-hv}a(v)\,dv.
\]
For each fixed $h>0$ in the range under consideration, the differentiated integrands for nearby arguments are dominated by $v^j e^{-hv/2}a(v)$, which is integrable by \eqref{e5.10}. The asymptotics of these integrals were obtained in Step 1.
Set $h=r-\theta_y$. The equation $F_A'(\theta_y)=y$ and the first derivative asymptotic give
\[
 y\sim D\alpha h^{-(\alpha+1)}L(1/h).
\]
Fix $0<\varepsilon<\alpha+1$. Potter's bounds \cite[Theorem~1.5.6]{BinghamGoldieTeugels1987} imply that, for all sufficiently small $h$,
\[
 c_\varepsilon h^\varepsilon
 \le L(1/h)\le C_\varepsilon h^{-\varepsilon},
\]
where $c_\varepsilon,C_\varepsilon>0$. Absorbing $D\alpha$ and the asymptotic comparison into new positive constants, we obtain
\[
 c'_\varepsilon h^{-(\alpha+1-\varepsilon)}
 \le y\le C'_\varepsilon h^{-(\alpha+1+\varepsilon)}.
\]
Taking logarithms and rearranging yields
\[
 \frac{\log y-\log C'_\varepsilon}{\alpha+1+\varepsilon}
 \le\log(1/h)
 \le\frac{\log y-\log c'_\varepsilon}{\alpha+1-\varepsilon}.
\]
Thus $|\log(r-\theta_y)|=\log(1/h)=O(\log y)$. Moreover, the same Potter bounds, applied for arbitrarily small positive $\varepsilon$, give $\log L(1/h)=o(\log(1/h))$. The second derivative asymptotic therefore yields
\begin{align*}
 \log F_A''(\theta_y)
 &=\log\!\bigl(D\alpha(\alpha+1)\bigr)
   +(\alpha+2)\log(1/h)+\log L(1/h)+o(1)\\
 &=(\alpha+2+o(1))\log(1/h)+O(1)
 =O(\log y).
\end{align*} Since $\theta_y\to r>0$, the logarithm of the prefactor is
\[
 -\log\theta_y-\frac12\log\bigl(2\pi F_A''(\theta_y)\bigr)=O(\log y).
\]
Taking logarithms in the saddlepoint estimate therefore yields
\begin{align*}
 \log\Pp(S_A>y)
 &=F_A(\theta_y)-\theta_yy+O(\log y)\\
 &=-ry+\Phi_A(y)+O(\log y)
 =-ry+\Phi(y)+o(\Phi(y)),
\end{align*}
where $\log y=o(\Phi(y))$ by Lemma~\ref{l5.1}. Since $R_A\ge0$, we have
\[
 \Pp(Z>y)\ge\Pp(S_A>y),
\]
and hence
\[
 \liminf_{y\to\infty}
 \frac{\log\Pp(Z>y)+ry}{\Phi(y)}\ge1.
\]
The upper bound from Step 1 gives the reverse limsup inequality. Together these prove \eqref{e5.11}.
\end{proof}

\begin{proof}[Proof of the one-point tail \eqref{e1.11} in Theorem~\ref{t1.2}]
For $Z=u^{(q)}(t,0)$, Proposition~\ref{p5.3} verifies \eqref{e5.10} with $r=(\rho\sqrt t)^{-1}$, $\alpha=1/2$, $D=D_{q,t}$, and $L(v)=\sqrt{\log v}$. Proposition~\ref{p5.4} therefore gives the tail expansion \eqref{e5.11}.

To identify the explicit coefficient in \eqref{e1.11}, it remains to compute $\Phi(y)$. Write $D=D_{q,t}$ and recall from \eqref{e5.1} that $G(h)\sim Dh^{-1/2}\sqrt{\log(1/h)}$. The minimizing condition $y=-G'(h_y)$ and \eqref{e5.6}, with $\alpha=1/2$, give
\begin{align*}
 yh_y&\sim\frac12G(h_y)
 \sim\frac D2h_y^{-1/2}\sqrt{\log(1/h_y)},\\
 y&\sim\frac D2h_y^{-3/2}\sqrt{\log(1/h_y)}.
\end{align*}
Taking logarithms, we obtain
\[
 \log y
 =\frac32\log(1/h_y)
  +\frac12\log\log(1/h_y)
  +\log(D/2)+o(1).
\]
Since $h_y\to0$, the second term is of smaller order than the first, and hence $\log(1/h_y)\sim(2/3)\log y$. Substituting this into the asymptotic relation for $yh_y$ yields
\[
 h_y\sim\left(\frac D{\sqrt6}\right)^{2/3}
 y^{-2/3}(\log y)^{1/3}.
\]
Moreover, \eqref{e5.4} gives $G(h_y)\sim2yh_y$, and therefore
\[
 \Phi(y)=yh_y+G(h_y)
 \sim3yh_y
 \sim\left(\frac{9D^2}{2}\right)^{1/3}(y\log y)^{1/3}.
\]
Using the value of $D_{q,t}$ in \eqref{e5.1} and recalling $H(y)=(y\log y)^{1/3}$, we conclude that
\begin{equation}\label{e5.12}
 \Phi(y)\sim
 \left(\frac{36\pi^2q^2}{\rho}\right)^{1/3}
 t^{-1/2}H(y).
\end{equation}
Substituting \eqref{e5.12} into \eqref{e5.11} gives
\[
 \log\Pp\{u^{(q)}(t,0)>y\}
 =-\frac{y}{\rho\sqrt t}
 +\left(\frac{36\pi^2q^2}{\rho}\right)^{1/3}
 t^{-1/2}H(y)+o(H(y)),
 \qquad y\to\infty.
\]
This is \eqref{e1.11}, completing the proof of the one-point tail assertion of Theorem~\ref{t1.2}.
\end{proof}

\subsection{Spatial extremes for associated fields}\label{s5.3}
We now use the matching one-point tail expansion to obtain the pointwise upper envelope and the full maximum limit. The increment bound controls the passage from the mesh to the continuous field. For the lower bounds, separated samples make the covariance error summable, while the tail expansion guarantees sufficiently many expected exceedances in each large annulus. Finding an exceedance in every sufficiently large annulus is what gives a full limit for the maximum.

\begin{proposition}\label{p5.5}
Let $Y=\{Y(x):x\in\R^d\}$, $d\ge1$, be stationary, nonnegative, associated, and continuous. Suppose that, for some positive constants $A,c,C,\zeta,\kappa,p_0$ and $0<\eta\le1$,
\begin{align}
 0\le\Cov(Y(x),Y(y))&\le Ce^{-c|x-y|^\zeta},\label{e5.13}\\
 \|Y(x)-Y(y)\|_p&\le Ap^\kappa|x-y|^\eta,
 \quad |x-y|\le1,\quad p\ge p_0.\label{e5.14}
\end{align}
Assume that $F(s)=\log\Ee e^{sY(0)}$ is finite for $0\le s<r$ and satisfies \eqref{e5.3} for some $r,D,\alpha>0$ and a measurable, eventually positive slowly varying function $L$. Let $\Phi$ be defined by \eqref{e5.2}, and set
\begin{equation}\label{e5.15}
 g(s)=r^{-1}\Phi(ds/r),\qquad
 M_Y(R)=\sup_{\|x\|_\infty\le R}Y(x).
\end{equation}
Suppose also that
\begin{equation}\label{e5.16}
 \log\Pp(Y(0)>y)=-ry+\Phi(y)+o(\Phi(y)),
 \qquad y\to\infty.
\end{equation}
Then, almost surely,
\begin{align}
 \limsup_{\substack{\|x\|_\infty\to\infty\\x\in[0,\infty)^d}}
 \frac{Y(x)-(d/r)\log\|x\|_\infty}
 {g(\log\|x\|_\infty)}&=1,\label{e5.17}\\
 \lim_{R\to\infty}
 \frac{M_Y(R)-(d/r)\log R}{g(\log R)}&=1.\label{e5.18}
\end{align}
Here $|\cdot|$ is Euclidean distance and $\|x\|_\infty=\max_i|x_i|$.
\end{proposition}

\begin{proof}
With $Z=Y(0)$, nonnegativity, finiteness of $F$ on $[0,r)$, and the assumed singularity \eqref{e5.3} verify all the hypotheses of Lemma~\ref{l5.1}. We may therefore use its conclusions: $\Phi$ is eventually increasing and regularly varying with index $\beta=\alpha/(\alpha+1)\in(0,1)$, $\Phi(y)=o(y)$, $\log y=o(\Phi(y))$, and the Chernoff bound \eqref{e5.5} holds. Put
\[
 A_n=\Phi(dn/r).
\]
In particular, $A_n\to\infty$, $\log n=o(A_n)$, and $A_{n+1}/A_n\to1$, the last limit following by squeezing $(n+1)/n$ between $1$ and $1+\varepsilon$ and using eventual monotonicity and regular variation. Since $A_n=o(n)$, the argument in the next display lies between $(1-\varepsilon)dn/r$ and $(1+\varepsilon)dn/r$ for every fixed $\varepsilon>0$ and all large $n$. Eventual monotonicity and regular variation of $\Phi$, followed by $\varepsilon\downarrow0$, give
\[
 \frac{\Phi(dn/r+(b/r)A_n+1)}{A_n}\longrightarrow1
 \quad\text{for every fixed }b>0.
\]

\emph{Step 1. Upper bounds.} Fix $b>1$ and choose $1<b_0<b$. For $z_n=dn/r+(b_0/r)A_n$, the Chernoff bound \eqref{e5.5} gives
\[
 \log\Pp(Y(0)>z_n)
 \le-dn-(b_0-1+o(1))A_n.
\]
Choose an integer $m$ with $m\eta\ge\kappa$, and put $\delta_n=n^{-m}$. Divide each coordinate interval of $[-e^n,e^n]^d$ into equal subintervals of length at most $\delta_n$, and let $G_n$ consist of the products of their endpoints. The grid has at most $Ce^{dn}n^{md}$ points, so stationarity and a union bound yield
\[
 \Pp\{\max_{x\in G_n}Y(x)>z_n\}
 \le Cn^{md}\exp\{-(b_0-1+o(1))A_n\}.
\]
These probabilities are summable because $\log n=o(A_n)$.

To pass from the grid to the continuous field, apply the modulus estimate \eqref{eB.4} with $Q=[-e^n,e^n]^d$, $p=n$, $\delta=\delta_n$, and $a=(b-b_0)A_n/r$. For all sufficiently large $n$,
\[
 \Pp\left\{\omega_Y([-e^n,e^n]^d;\delta_n)
              >\frac{b-b_0}{r}A_n\right\}
 \le Ce^{dn}n^{md}
       \left(\frac{C n^{\kappa-m\eta}}{A_n}\right)^n.
\]
The logarithm of the right-hand side is at most $dn+O(n)+O(\log n)-n\log A_n$, which is eventually at most $-2n$ since $m\eta\ge\kappa$ and $A_n\to\infty$. Thus these probabilities are also summable. Borel--Cantelli gives
\[
 M_Y(e^n)\le\frac{dn}{r}+\frac b r A_n
 \qquad\text{for all sufficiently large }n,\quad\text{a.s.}
\]
For $e^n\le R<e^{n+1}$, monotonicity of $M_Y$ and eventual monotonicity of $g$ give
\[
 \frac{M_Y(R)-(d/r)\log R}{g(\log R)}
 \le\frac{d+bA_{n+1}}{A_n}\longrightarrow b.
\]
Taking rational $b\downarrow1$ proves the maximum upper bound. Since $Y(x)\le M_Y(\|x\|_\infty)$, it also proves the pointwise upper bound.

\emph{Step 2. Lower bounds from the one-point tail.} Fix $0<b<1$. In the rectangle
\[
 Q_n=[e^{n-1},e^n]\times[0,e^n]^{d-1},
\]
take a rectangular lattice $G_n$ of spacing $D_n=L_1n^{1/\zeta}$, with $L_1>0$ chosen below. Its number $m_n$ of points satisfies
\[
 \log m_n=dn-(d/\zeta)\log n+O(1).
\]
For $a_n=dn/r+(b/r)A_n$, the tail expansion \eqref{e5.16} gives
\[
 \log\Pp(Y(0)>a_n+1)
 =-dn+(1-b+o(1))A_n.
\]
Hence, for all sufficiently large $n$,
\[
 m_n\Pp(Y(0)>a_n+1)
 \ge\exp\{(1-b)A_n/2\}.
\]

For $a\ge1$, splitting the exponential into two factors gives
\[
 \sum_{\ell\in\mathbb Z^d\setminus\{0\}}e^{-a|\ell|^\zeta}
 \le e^{-a/2}\sum_{\ell\ne0}e^{-|\ell|^\zeta/2}
 \le Ce^{-a/2}.
\]
Summing \eqref{e5.13} over lattice displacements therefore yields a constant $c_1>0$ such that
\[
 \sum_{i<j}\Cov(Y(x_i),Y(x_j))
 \le Cm_ne^{-c_1D_n^\zeta}
 \le C\exp\{(d-c_1L_1^\zeta)n\},
 \qquad x_i,x_j\in G_n.
\]
Choose $L_1$ with $c_1L_1^\zeta>d+1$. The sampled variables are associated and square-integrable, the latter because $F(s)<\infty$ for $0<s<r$. Lemma~\ref{l2.4}, with unit threshold margin, now gives
\[
 \Pp\{\max_{x\in G_n}Y(x)\le a_n\}
 \le\exp\{-\exp((1-b)A_n/2)\}+Ce^{-n}.
\]
The probabilities are summable. By Borel--Cantelli, almost surely, every sufficiently large $Q_n$ contains a sampled point $x_n$ such that $Y(x_n)>a_n$.

Since $x_n\in[-e^n,e^n]^d$, we have $M_Y(e^n)>a_n$. For $e^n\le R<e^{n+1}$ and all sufficiently large $n$,
\[
 \frac{M_Y(R)-(d/r)\log R}{g(\log R)}
 \ge\frac{bA_n-d}{A_{n+1}}\longrightarrow b.
\]
This proves the maximum lower bound. To obtain the pointwise lower bound from the same sampled points, put $s_n=\log\|x_n\|_\infty\in[n-1,n]$. Since $g(s_n)\le g(n)=A_n/r$ for large $n$,
\[
 \frac{Y(x_n)-(d/r)s_n}{g(s_n)}
 >\frac{(b/r)A_n}{g(s_n)}\ge b.
\]
The points $x_n$ tend to infinity in $[0,\infty)^d$. Intersecting the probability-one events for rational $b\uparrow1$ proves both lower bounds. Together with Step 1, this establishes \eqref{e5.17} and \eqref{e5.18}.
\end{proof}

\begin{proof}[Proof of Theorem~\ref{t1.2}]
Section~\ref{s5.2} proves the one-point tail \eqref{e1.11}. For $Y(x)=u^{(q)}(t,x)$, Proposition~\ref{p2.3} gives stationarity, association, and
\[
 0\le\Cov(Y(x),Y(y))\le q\sqrt{t/\pi}\,e^{-|x-y|^2/(4t)}.
\]
The field has continuous paths, and Lemmas~\ref{l2.2} and~\ref{lB.1} give $\|Y(x)-Y(y)\|_p\le A_{q,t}p|x-y|^{1/2}$. Equation~\eqref{e5.1} verifies the critical-singularity assumption, and the one-point tail \eqref{e1.11}, together with \eqref{e5.12}, gives \eqref{e5.16}. Thus all the hypotheses of Proposition~\ref{p5.5} hold with $d=1$, $\zeta=2$, $\kappa=1$, and $\eta=1/2$. Since $H(as)/H(s)=\bigl(a\log(as)/\log s\bigr)^{1/3}\to a^{1/3}$ for every fixed $a>0$, \eqref{e5.12} gives
\begin{align*}
 g(s)&=\rho\sqrt t\,\Phi(\rho\sqrt t\,s)\\
 &\sim\left(\frac{36\pi^2q^2}{\rho}\right)^{1/3}
       t^{-1/2}(\rho\sqrt t)^{4/3}H(s)\\
 &=\rho(36\pi^2q^2)^{1/3}t^{1/6}H(s)=B_{q,t}H(s).
\end{align*}
The pointwise limsup and the full maximum limit are \eqref{e1.12}--\eqref{e1.13}.
\end{proof}

\begin{proof}[Proof of Corollary~\ref{c1.3}]
Fix $q,t>0$ on the probability-one event for Theorems~\ref{t1.1} and~\ref{t1.2}. If $b>B_{q,t}$, choose $b'\in(B_{q,t},b)$. The pointwise limsup implies that, for all large $x$, the centered height is at most $b'H(\log x)$, so $\mathcal E_{q,t}(b)$ is bounded. If $b<B_{q,t}$, choose $b'\in(b,B_{q,t})$; arbitrarily large $x$ have centered height greater than $b'H(\log x)$, so $\mathcal E_{q,t}(b)$ is unbounded. Taking $b=0$ proves unboundedness of the critical high-peak set. Choose a deterministic sequence $\eps_k\downarrow0$ in $(0,\rho)$ and intersect the probability-one events for the dimensions of $\cP_t^{(q)}(\rho-\eps_k)$. For each $\eps=\eps_k$ and each $b$, outside a bounded interval,
\[
 \mathcal E_{q,t}(b)\subset\cP_t^{(q)}(\rho-\eps),\qquad
 \DimH\mathcal E_{q,t}(b)\le\eps/\rho,
\]
since $H(\log x)=o(\log x)$ and bounded sets have macroscopic Hausdorff dimension zero. Let $k\to\infty$ and use Theorem~\ref{t1.1}. These implications are deterministic on the chosen event and hold simultaneously for every $b\in\R$.
\end{proof}

\section{Further spatial consequences and~uniformly positive bounded initial profiles}
\label{s6}
Spatial ergodicity gives the asymptotic proportion of low-density points. Branching comparison then extends the exact first-order laws to uniformly positive bounded initial profiles and gives upper and lower bounds at second order.

\subsection{Low-density regions and high--low excursions}
\label{s6.1}

For the unit initial density, the high peaks coexist with a positive spatial fraction below a deterministic level $K_t<\Ee u(t,x)=1$.

\begin{proposition}\label{p6.1}
For every fixed $t>0$, there is a deterministic $K_t\in[0,1)$ such that, almost surely,
\begin{equation}\label{e6.1}
 \lim_{R\to\infty}\frac1R
 \left|\{x\in[0,R]:u(t,x)\le K_t\}\right|
 =\Pp\{u(t,0)\le K_t\}>0,
\end{equation}
where $|\cdot|$ denotes Lebesgue measure. Consequently,
\begin{equation}\label{e6.2}
 \DimH\{x\ge0:u(t,x)\le K_t\}=1
 \qquad\text{almost surely}.
\end{equation}
\end{proposition}

Combining this low-level set with the unbounded high-peak sets gives recurrent high--low excursions:

\begin{corollary}\label{c6.2}
For every fixed $t>0$, almost surely,
\begin{equation}\label{e6.3}
 \limsup_{x\to\infty}u(t,x)=\infty,
 \qquad
 \liminf_{x\to\infty}u(t,x)\le K_t<1.
\end{equation}
Moreover, there are $x_1<y_1<x_2<y_2<\cdots$ such that $u(t,x_n)\to\infty$ and $u(t,y_n)\le K_t$ for every $n$.
\end{corollary}

\begin{proof}[Proof of Proposition~\ref{p6.1}]
Fix $t>0$. The mean identity and Proposition~\ref{p2.3} give
\begin{equation}\label{e6.4}
 \Ee u(t,0)=1,\qquad \Var(u(t,0))=\sqrt{t/\pi}>0.
\end{equation}
If $\Pp\{u(t,0)<1\}=0$, then $u(t,0)-1\ge0$ almost surely and has expectation zero. This would imply $u(t,0)=1$ almost surely, contradicting \eqref{e6.4}. Hence $\Pp\{u(t,0)<1\}>0$. Also,
\[
 \{u(t,0)<1\}=\bigcup_{m\ge2}\{u(t,0)\le1-m^{-1}\}.
\]
Since $\Pp\{u(t,0)<1\}>0$, the countable union above implies that there exists a deterministic integer $m(t)\ge2$ such that
\[
 \Pp\{u(t,0)\le1-m(t)^{-1}\}>0.
\]
Set $K_t=1-m(t)^{-1}$. Write $q_t=\Pp\{u(t,0)\le K_t\}>0$. By Proposition~\ref{p2.3}, the stationary field $u(t,\cdot)$ is ergodic under spatial translations. Applying the spatial ergodic theorem to the bounded measurable observable $\one_{\{u(t,0)\le K_t\}}$ yields
\[
 \frac1R\int_0^R\one_{\{u(t,x)\le K_t\}}\,dx
 \longrightarrow\Ee\one_{\{u(t,0)\le K_t\}}=q_t
 \qquad\text{almost surely},
\]
which is \eqref{e6.1}.

Work on the probability-one event of this convergence, and put $E_t=\{x\ge0:u(t,x)\le K_t\}$ and $A(R)=|E_t\cap[0,R]|$. Then $A(R)=q_tR+o(R)$, so
\[
 |E_t\cap\cS_n|
 =A(e^n)-A(e^{n-1})
 =q_t(1-e^{-1})e^n+o(e^n)\ge ce^n
\]
for all sufficiently large $n$, where one may take $c=q_t(1-e^{-1})/2>0$. Fix $0\le\gamma<1$ and any admissible finite interval cover of $E_t\cap\cS_n$. If $1\le|I_j|\le e^n$ for every $j$, then $r^\gamma\ge r$ for $r=|I_j|/e^n\in(0,1]$, and therefore
\[
 \sum_j\left(\frac{|I_j|}{e^n}\right)^\gamma
 \ge e^{-n}\sum_j|I_j|
 \ge e^{-n}|E_t\cap\cS_n|\ge c.
\]
A cover containing an interval longer than $e^n$ has cost at least one. Taking the infimum over covers gives $\nu_\gamma^n(E_t)\ge\min\{c,1\}$ for all sufficiently large $n$. Thus $\sum_n\nu_\gamma^n(E_t)=\infty$ for every $\gamma<1$, on the same event, and $\DimH E_t\ge1$. Together with the upper bound following \eqref{e2.3}, this gives $\DimH E_t=1$ and proves \eqref{e6.2}.
\end{proof}

\begin{proof}[Proof of Corollary~\ref{c6.2}]
Fix $a\in(0,\rho)$. On the intersection of the events of probability one in Theorem~\ref{t1.1} and Proposition~\ref{p6.1}, we have
\[
 \DimH\cP_t(a)=1-a/\rho>0,\qquad
 \DimH E_t=1,
 \qquad E_t=\{x\ge0:u(t,x)\le K_t\}.
\]
Both sets are unbounded, because bounded subsets of $[0,\infty)$ have macroscopic dimension zero. Starting with $y_0=0$, choose recursively
\[
 x_n\in\cP_t(a),\quad x_n>\max\{y_{n-1},e^n\},
 \qquad y_n\in E_t,\quad y_n>x_n.
\]
Then $x_1<y_1<x_2<y_2<\cdots$, and
\[
 u(t,x_n)\ge a\sqrt t\log x_n\ge a\sqrt t\,n\longrightarrow\infty,
 \qquad u(t,y_n)\le K_t.
\]
Since $x_n,y_n\to\infty$, these two subsequences also prove \eqref{e6.3}.
\end{proof}

\subsection{Uniformly positive initial profiles}
\label{s6.2}

The exact first-order behavior also persists when the initial density is not constant. The branching property gives a coupling $u^{(m)}\le u^f\le u^{(M)}$ whenever $m\le f\le M$. Since the two constant-density fields have the same first-order coefficient, this comparison yields exact first-order results and second-order bounds for $u^f$.

\begin{corollary}\label{c6.3}
Let $f$ be deterministic and Borel, with
\begin{equation}\label{e6.5}
 0<m\le f(x)\le M<\infty\qquad\text{for a.e. }x\in\R.
\end{equation}
For fixed $t>0$, almost surely,
\begin{equation}\label{e6.6}
 \frac{M_t^f(R)}{\sqrt t\log R}\longrightarrow\rho,\qquad
 \DimH\cP_t^f(a)=(1-a/\rho)_+\quad\text{for all }a>0.
\end{equation}
The set $\cP_t^f(a)$ is bounded for $a>\rho$, and $\cP_t^f(\rho)$ is unbounded with dimension zero. Furthermore,
\begin{equation}\label{e6.7}
 \begin{aligned}
 B_{m,t}&\le\liminf_{R\to\infty}
 \frac{M_t^f(R)-\rho\sqrt t\log R}{H(\log R)}\\
 &\le\limsup_{R\to\infty}
 \frac{M_t^f(R)-\rho\sqrt t\log R}{H(\log R)}\le B_{M,t}.
 \end{aligned}
\end{equation}
The pointwise spatial upper envelope satisfies
\[
 B_{m,t}\le\limsup_{x\to\infty}
 \frac{u^f(t,x)-\rho\sqrt t\log x}{H(\log x)}
 \le B_{M,t}.
\]
Moreover,
\begin{equation}\label{e6.8}
 \lim_{y\to\infty}\sup_{x\in\R}
 \left|-\frac{\sqrt t}{y}\log\Pp_f\{u^f(t,x)>y\}-\rho^{-1}\right|=0.
\end{equation}
\end{corollary}

\begin{lemma}\label{l6.4}
Under \eqref{e6.5}, for every fixed $t>0$ there is a coupling of the continuous densities such that
\begin{equation}\label{e6.9}
 u^{(m)}(t,x)\le u^f(t,x)\le u^{(M)}(t,x),\qquad x\in\R,
 \quad\text{almost surely}.
\end{equation}
\end{lemma}
\begin{proof}
Choose a representative with $m\le f\le M$ everywhere and independent superprocesses $X^{[0]},X^{[1]},X^{[2]}$ started from $m\,dx,(f-m)\,dx,(M-f)\,dx$. The branching property \cite{Perkins2002} gives
\[
 X_t^{[0]}\overset{\mathrm{law}}=X_t^{(m)},\qquad
 X_t^{[0]}+X_t^{[1]}\overset{\mathrm{law}}=X_t^f,\qquad
 X_t^{[0]}+X_t^{[1]}+X_t^{[2]}\overset{\mathrm{law}}=X_t^{(M)}.
\]
For these locally finite initial measures, the identity follows from the log-Laplace functional: for $\phi\in C_c(\R)_+$,
\[
 \Ee e^{-\langle X_t^{[0]}+X_t^{[1]},\phi\rangle}
 =e^{-\langle m\,dx,V_t\phi\rangle}
  e^{-\langle(f-m)\,dx,V_t\phi\rangle}
 =e^{-\langle f\,dx,V_t\phi\rangle}.
\]
The integrals are finite because $0\le V_t\phi\le P_t\phi$ and $\int V_t\phi\le\|\phi\|_1$, so the finite-volume identities pass to bounded initial densities by monotone convergence. At the fixed time $t$, choose continuous versions $u^{[i]}(t,\cdot)$ and set
\[
 u^{(m)}=u^{[0]},\qquad
 u^f=u^{[0]}+u^{[1]},\qquad
 u^{(M)}=u^{[0]}+u^{[1]}+u^{[2]}.
\]
These continuous densities have the required laws and are ordered for every $x$, proving \eqref{e6.9}.
\end{proof}

\begin{proof}[Proof of Corollary~\ref{c6.3}]
Under the branching coupling,
\[
 M_t^{(m)}(R)\le M_t^f(R)\le M_t^{(M)}(R),\qquad
 \cP_t^{(m)}(a)\subset\cP_t^f(a)\subset\cP_t^{(M)}(a).
\]
Theorem~\ref{t1.1} gives \eqref{e6.6}, simultaneously in $a$, and boundedness for $a>\rho$. Theorem~\ref{t1.2} gives \eqref{e6.7} and its pointwise counterpart. The critical set contains the unbounded set $\cP_t^{(m)}(\rho)$ and has dimension zero by the first-order spectrum.

For the uniform tail, stationarity of the endpoint fields gives
\[
 \Pp\{u^{(m)}(t,0)>y\}
 \le\Pp_f\{u^f(t,x)>y\}
 \le\Pp\{u^{(M)}(t,0)>y\},\qquad x\in\R.
\]
Put
\[
 A_q(y)=-\frac{\sqrt t}{y}\log\Pp\{u^{(q)}(t,0)>y\},\qquad
 A_f(y,x)=-\frac{\sqrt t}{y}\log\Pp_f\{u^f(t,x)>y\}.
\]
The tail lower bound ensures finiteness for large $y$, and the comparison gives
\[
 A_M(y)\le A_f(y,x)\le A_m(y),\qquad x\in\R.
\]
Consequently,
\[
 \sup_x|A_f(y,x)-\rho^{-1}|
 \le\max\{|A_m(y)-\rho^{-1}|,|A_M(y)-\rho^{-1}|\}
 \longrightarrow0,
\]
by \eqref{e1.5}. This is \eqref{e6.8}.
\end{proof}

\begin{remark}
The lower comparison also proves \eqref{e1.14} for $u^f$. The normalized maximum and pointwise upper envelope satisfy the second-order comparison bounds stated in Corollary~\ref{c6.3}. The almost-sure assertions concern each fixed deterministic profile and each fixed positive time.
\end{remark}

\appendix

\section{Justification of the pointwise cumulant formula}\label{sA}
We prove Proposition~\ref{p3.1} by the single-test derivative recursion of Konno--Shiga. The finite-order formulation is the one used by Sugitani in (3.30)--(3.34). Those formulas concern the occupation measure, with linear term $Q_t\phi=\int_0^tP_s\phi\,ds$. For the fixed-time density the linear term is $P_t\phi$. If the density kernels are written in Sugitani's coefficient convention as $\widehat v_n$, then
\[
 \widehat v_n=2^{n-1}v_n,\qquad
 2\sum_{n\ge2}(\theta/2)^n\int\widehat v_n
 =\sum_{n\ge2}\theta^n\int v_n.
\]
This gives the factor $1/2$ in \eqref{e3.3}.

\begin{proof}[Proof of Proposition~\ref{p3.1}]
By translation invariance it suffices to take $x=0$. Fix $\eta\in C_c^\infty(\R)_+$ with $\int\eta=1$ and set $\eta_\varepsilon(y)=\varepsilon^{-1}\eta(y/\varepsilon)$. For the compactly supported test $\eta_\varepsilon$, let
\[
 V_t(\theta\eta_\varepsilon)
 =\theta P_t\eta_\varepsilon
 -\frac12\int_0^tP_{t-s}
       \bigl(V_s(\theta\eta_\varepsilon)^2\bigr)\,ds.
\]
The initial measure $q\,dx$ belongs to the weighted state space of Konno--Shiga: for $1<p<2$, $\int q(1+y^2)^{-p/2}\,dy<\infty$. Their log-Laplace formula \cite[(2.1)]{KonnoShiga1988} applies to this test. Put
\[
 A_n^\varepsilon(t,y)
 :=(-1)^{n-1}\partial_\theta^n
       V_t(\theta\eta_\varepsilon)(y)\big|_{\theta=0+}.
\]
Lemma~2.1 and (2.3) of that paper give
\begin{align*}
 A_1^\varepsilon(t)&=P_t\eta_\varepsilon,\\
 A_n^\varepsilon(t)
 &=\sum_{k=1}^{n-1}\binom{n-1}{k}
       \int_0^tP_{t-s}
       (A_k^\varepsilon(s)A_{n-k}^\varepsilon(s))\,ds\\
 &=\frac12\sum_{k=1}^{n-1}\binom nk
       \int_0^tP_{t-s}
       (A_k^\varepsilon(s)A_{n-k}^\varepsilon(s))\,ds.
\end{align*}
For the last equality, pair $k$ with $n-k$ and use $\binom{n-1}{k}+\binom{n-1}{k-1}=\binom nk$. Consequently $v_n^\varepsilon:=A_n^\varepsilon/n!$ satisfies \eqref{e3.3}, with $v_1^\varepsilon(t)=P_t\eta_\varepsilon$. The log-Laplace formula and the finite-order moment identities in \cite[Lemma~2.2(iii)]{KonnoShiga1988} give
\begin{equation}\label{eA.1}
 \kappa_n\left(\int_\R\eta_\varepsilon(y)u^{(q)}(t,y)\,dy\right)
 =q\,n!\int_\R v_n^\varepsilon(t,y)\,dy.
\end{equation}

We record the bounds that justify the point limit and integration of the derivatives. For every fixed $n$ there are finite $a_n,b_n$, independent of $\varepsilon$, such that
\begin{equation}\label{eA.2}
 \|v_n^\varepsilon(t)\|_1\le a_nt^{(n-1)/2},\qquad
 \|v_n^\varepsilon(t)\|_\infty\le b_nt^{(n-2)/2}.
\end{equation}
The same estimates hold for $v_n$. For $n=1$, use $\|P_t\eta_\varepsilon\|_1=1$ and $\|P_t\eta_\varepsilon\|_\infty\le(2\pi t)^{-1/2}$. If the bounds hold below order $n$, the product estimate $\|fg\|_1\le\|f\|_1\|g\|_\infty$ and the heat-semigroup bounds give
\begin{align*}
 \|v_n^\varepsilon(t)\|_1
 &\le\frac12\sum_{k=1}^{n-1}a_kb_{n-k}
       \int_0^t s^{(n-3)/2}\,ds
 =\frac{t^{(n-1)/2}}{n-1}\sum_{k=1}^{n-1}a_kb_{n-k},\\
 \|v_n^\varepsilon(t)\|_\infty
 &\le\frac1{2\sqrt{2\pi}}\sum_{k=1}^{n-1}a_kb_{n-k}
       \int_0^t(t-s)^{-1/2}s^{(n-3)/2}\,ds\\
 &=\frac{t^{(n-2)/2}}{2\sqrt{2\pi}}
       \operatorname{B}\!\left(\frac{n-1}{2},\frac12\right)
       \sum_{k=1}^{n-1}a_kb_{n-k}.
\end{align*}
Both integrals are finite for $n\ge2$; here $\operatorname{B}$ is the beta function. These estimates close the induction and give finite Lebesgue integrals in every term of the derivative and moment recursions used above.

Next put $D_n^\varepsilon(t)=\|v_n^\varepsilon(t)-v_n(t)\|_1$. Translation continuity of the heat kernel gives
\[
 D_1^\varepsilon(t)
 \le\int\eta(z)\|p_t(\cdot-\varepsilon z)-p_t\|_1\,dz
 \longrightarrow0.
\]
For $n\ge2$, subtract the product terms in the two recursions:
\[
 v_k^\varepsilon v_{n-k}^\varepsilon-v_kv_{n-k}
 =(v_k^\varepsilon-v_k)v_{n-k}^\varepsilon
   +v_k(v_{n-k}^\varepsilon-v_{n-k}).
\]
Thus
\begin{align*}
 D_n^\varepsilon(t)\le\frac12\sum_{k=1}^{n-1}\int_0^t
 \bigl[D_k^\varepsilon(s)\|v_{n-k}^\varepsilon(s)\|_\infty
       +\|v_k(s)\|_\infty D_{n-k}^\varepsilon(s)\bigr]ds.
\end{align*}
The integrand tends to zero by induction and is bounded by $C_ns^{(n-3)/2}$, since $D_j^\varepsilon(s)\le2a_js^{(j-1)/2}$. Dominated convergence gives
\begin{equation}\label{eA.3}
 D_n^\varepsilon(t)\longrightarrow0,\qquad
 \int v_n^\varepsilon(t,y)\,dy\longrightarrow\int v_n(t,y)\,dy.
\end{equation}

Finally, for every integer $m\ge4$, the spatial increment estimate and Minkowski's inequality yield
\begin{align*}
 \left\|\int\eta_\varepsilon(y)u^{(q)}(t,y)\,dy-u^{(q)}(t,0)\right\|_m
 &\le\int\eta_\varepsilon(y)
       \|u^{(q)}(t,y)-u^{(q)}(t,0)\|_m\,dy\\
 &\le C_{q,t}m\varepsilon^{1/2}
       \int\eta(z)|z|^{1/2}\,dz\longrightarrow0.
\end{align*}
Lower orders follow by Lyapunov's inequality. Jensen's inequality and Proposition~\ref{p2.1}, with scaling, give uniform moment bounds for the spatial averages. For nonnegative $a,b$, $|a^j-b^j|\le j|a-b|(a+b)^{j-1}$; H\"older's inequality therefore shows convergence of every fixed moment. Coefficient extraction in \eqref{e3.1} expresses each cumulant as a polynomial in the first $n$ moments, so cumulants also converge. Passing to the limit in \eqref{eA.1} proves Proposition~\ref{p3.1}.
\end{proof}

\section{Scaling and spatial modulus calculations}\label{sB}
We give the scaling and spatial modulus calculations deferred from Section~\ref{s2}. The increment and chaining bounds follow from the moment estimate \eqref{e2.4}, Walsh's isometry, and the Burkholder--Davis--Gundy inequality.

\subsection{Constant initial density}
\begin{proof}[Proof of Lemma~\ref{l2.2}]
Set $S_q(s,y)=(s/q^2,y/q)$ and $\widetilde W(A)=q^{3/2}W(S_qA)$ for Borel sets of finite measure. Then $\widetilde W$ is white noise, since
\[
 \Ee[\widetilde W(A)\widetilde W(B)]
 =q^3|S_q(A\cap B)|=|A\cap B|.
\]
Set $v(t,x)=q\,u(t/q^2,x/q)$. Under $(s,y)=(q^2a,qb)$,
\[
 p_{(t-s)/q^2}((x-y)/q)=qp_{t-s}(x-y),\qquad
 \sqrt{u(s/q^2,y/q)}=q^{-1/2}\sqrt{v(s,y)}.
\]
The white noise scales according to $W(d(s/q^2),d(y/q))=q^{-3/2}\widetilde W(ds,dy)$. Thus \eqref{e1.1} gives
\begin{align*}
 v(t,x)-q
 &=q\int_0^{t/q^2}\int_\R
 p_{t/q^2-a}(x/q-b)\sqrt{u(a,b)}\,W(da,db)\\
 &=\bigl(q\cdot q\cdot q^{-1/2}\cdot q^{-3/2}\bigr)
 \int_0^t\int_\R
 p_{t-s}(x-y)\sqrt{v(s,y)}\,\widetilde W(ds,dy)\\
 &=\int_0^t\int_\R
 p_{t-s}(x-y)\sqrt{v(s,y)}\,\widetilde W(ds,dy).
\end{align*}
The transformed integrand is predictable for the filtration $\widetilde{\cF}_s=\cF_{s/q^2}$. Uniqueness in law for the nonnegative superprocess density proves the claim.
\end{proof}

\subsection{The spatial increment estimate}
\begin{lemma}\label{lB.1}
For every $T>0$, there is $A_T<\infty$ such that, for all $t\in(0,T]$, $p\ge4$, and $x,y\in\R$,
\begin{equation}\label{eB.1}
 \|u(t,x)-u(t,y)\|_p\le A_Tp|x-y|^{1/2}.
\end{equation}
\end{lemma}

\begin{proof}
Let $h=x-y$ and $K_s(z)=p_{t-s}(x-z)-p_{t-s}(y-z)$. The deterministic terms in the two mild equations cancel. For $0\le a\le t$, define the continuous martingale
\[
 M_a=\int_0^a\int_\R K_s(z)\sqrt{u(s,z)}\,W(ds,dz).
\]
Then $M_t=u(t,x)-u(t,y)$ and
\[
 \langle M\rangle_t
 =\int_0^t\int_\R K_s(z)^2u(s,z)\,dz\,ds.
\]
The Burkholder--Davis--Gundy inequality in the form $\|M_t\|_p\le C\sqrt p\,\|\langle M\rangle_t^{1/2}\|_p$, followed by Minkowski's integral inequality in $L^{p/2}$, gives
\begin{align}
 \|u(t,x)-u(t,y)\|_p^2
 &\le Cp\left\|\int_0^t\int_\R K_s(z)^2u(s,z)\,dz\,ds\right\|_{p/2}
 \notag\\
 &\le Cp\int_0^t\int_\R K_s(z)^2\|u(s,z)\|_{p/2}\,dz\,ds
 \le C_Tp^2I_t(h),\label{eB.2}
\end{align}
where \eqref{e2.4} applies because $p/2\ge2$. To evaluate the deterministic integral, use
\[
 \int_\R p_r(z)^2\,dz=p_{2r}(0),\qquad
 \int_\R p_r(z+h)p_r(z)\,dz=p_{2r}(h).
\]
Consequently,
\begin{align*}
 I_t(h)&=\int_0^t\int_\R|p_r(z+h)-p_r(z)|^2\,dz\,dr\\
       &=2\int_0^t\{p_{2r}(0)-p_{2r}(h)\}\,dr\\
       &=\frac1{\sqrt\pi}\int_0^t
       r^{-1/2}(1-e^{-h^2/(4r)})\,dr.
\end{align*}
For $h\ne0$, the substitution $v=h^2/(4r)$ and integration by parts give
\begin{equation}\label{eB.3}
 \begin{split}
 I_t(h)&\le\frac1{\sqrt\pi}\int_0^\infty
 r^{-1/2}(1-e^{-h^2/(4r)})\,dr\\
 &=\frac{|h|}{2\sqrt\pi}\int_0^\infty
 v^{-3/2}(1-e^{-v})\,dv
 =\frac{|h|}{\sqrt\pi}\int_0^\infty v^{-1/2}e^{-v}\,dv
 =|h|.
 \end{split}
\end{equation}
The boundary term vanishes since $v^{-1/2}(1-e^{-v})\to0$ both as $v\downarrow0$ and as $v\to\infty$; the remaining integral is $\Gamma(1/2)=\sqrt\pi$. For $h=0$ the claim is immediate. Combine \eqref{eB.2} and \eqref{eB.3}.
\end{proof}

\subsection{A quantitative modulus bound}\label{sB.3}
We prove the modulus bound used in Lemma~\ref{l2.6} and Proposition~\ref{p5.5} by a dyadic argument, keeping constants uniform in the moment order.

Let $Y$ be a continuous random field on $\R^d$ such that
\[
 \|Y(x)-Y(y)\|_p\le Ap^\kappa|x-y|^\eta,
 \qquad |x-y|\le1,\quad p\ge p_0,
\]
where $A,\kappa>0$ and $0<\eta\le1$. For a rectangle $Q=\prod_{i=1}^d[a_i,b_i]$ with side lengths $L_i=b_i-a_i>0$, set
\[
 \omega_Y(Q;\delta)=
 \sup_{\substack{x,y\in Q\\\|x-y\|_\infty\le\delta}}|Y(x)-Y(y)|.
\]
There is $C<\infty$, depending only on $d,\eta$, such that, for $0<\delta\le1$, $a>0$, and $p\ge\max\{p_0,2(d+1)/\eta\}$,
\begin{equation}\label{eB.4}
 \Pp\{\omega_Y(Q;\delta)>a\}
 \le C\prod_{i=1}^d(1+L_i/\delta)
       \left(\frac{CAp^\kappa\delta^\eta}{a}\right)^p.
\end{equation}

Enlarge $Q$ by $2\delta$ in each coordinate and intersect the enlargement with the grids $(\delta2^{-j}\mathbb Z)^d$, $j\ge0$. Let $D_j$ be the largest increment over coordinate-neighbor edges of the $j$th grid. There are at most $C_d\prod_i(1+L_i/\delta)2^{jd}$ such edges. For $x\in Q$, project coordinatewise to
\[
 \pi_j(x)_i=\delta2^{-j}\left\lfloor\frac{x_i}{\delta2^{-j}}\right\rfloor.
\]
Successive projections are joined by at most $d$ finer edges, while $\|x-y\|_\infty\le\delta$ implies that $\pi_0(x)$ and $\pi_0(y)$ are joined by at most $2d$ coarsest edges. Telescoping and continuity give
\[
 \omega_Y(Q;\delta)\le C_d\sum_{j\ge0}D_j.
\]
Choose $c_{d,\eta}>0$ so that $C_dc_{d,\eta}\sum_{j\ge0}2^{-j\eta/2}=1$. Markov's inequality and a union bound over the edges yield
\begin{align*}
 \Pp\{D_j>c_{d,\eta}a2^{-j\eta/2}\}
 &\le C_d\prod_i(1+L_i/\delta)2^{jd}
       \left(\frac{Ap^\kappa(\delta2^{-j})^\eta}
                        {c_{d,\eta}a2^{-j\eta/2}}\right)^p\\
 &\le C\prod_i(1+L_i/\delta)
       \left(\frac{CAp^\kappa\delta^\eta}{a}\right)^p
       2^{-j(p\eta/2-d)}.
\end{align*}
For the stated range of $p$, summing the last factor over $j$ gives at most two. A union bound over the thresholds proves \eqref{eB.4}.
For $Y(x)=u(t,x)$, Lemma~\ref{lB.1} gives the increment assumption with $d=1$, $\kappa=1$, $\eta=1/2$, and $p_0=4$. Thus \eqref{eB.4} proves Lemma~\ref{l2.6}.

\section{Analytic properties of the cumulant and log-Laplace equations}\label{sC}
The positive cumulant equation requires a construction from measure initial data and a continuation criterion up to blow-up. Its exterior mass bound allows the local profile in Section~\ref{s4} to be integrated. For the absorption equation, convergence of the heat--reaction approximation is used in Section~\ref{s5.2} to pass the complete Bernstein property to the log-Laplace exponent.

\subsection{Construction, regularity, and continuation of the cumulant equation}\label{sC.1}
\begin{lemma}\label{lC.1}
For $z\ge0$, the series \eqref{e4.2} converges normally in $C_0(\R)$ on each $[a,b]\subset(0,\infty)$ with $z\sqrt b<R_*$. Its sum belongs to $C((0,R_*^2/z^2);L^1\cap C_0)$ for $z>0$, is the minimal nonnegative mild solution of
\begin{equation}\label{eC.1}
 W_z(t)=zp_t+\frac12\int_0^tP_{t-s}(W_z(s)^2)\,ds,
\end{equation}
and is classical at positive times. Its initial trace is
\[
 \lim_{t\downarrow0}\int_\R W_z(t,x)\phi(x)\,dx=z\phi(0),
 \qquad \phi\in C_c(\R).
\]
Every nonnegative mild solution of \eqref{eC.1} dominates the series \eqref{e4.2} at every point of its interval of existence, even if that series is infinite. The solution $W_1$ extends uniquely from any $a_0\in(0,R_*^2)$ to a maximal solution in $L^1\cap C_0$ with endpoint $T_*\ge R_*^2$. This continuation is independent of $a_0$, preserves the original mild equation and initial trace, and satisfies
\[
 T_*<\infty\quad\Longrightarrow\quad
 \lim_{t\uparrow T_*}\|W_1(t)\|_\infty=\infty.
\]
For $z=0$, the series sum and its minimal continuation are identically zero.
\end{lemma}

\begin{proof}
By the Gaussian-mixture bound and scaling,
\[
 \sup_xv_n(t,x)\le\sqrt{\frac{n}{2\pi t}}\,c_n(t),\qquad
 c_n(t)=t^{(n-1)/2}c_n.
\]
Thus, for $0<a\le t\le b$ and $z\sqrt b<R_*$,
\[
 z^n\sup_{\substack{a\le t\le b\\x\in\R}}v_n(t,x)
 \le z^n\sqrt{\frac{n}{2\pi a}}\,b^{(n-1)/2}c_n.
\]
The $n$th root of the right-hand side tends to $z\rho\sqrt b<1$, proving normal convergence. Each kernel is continuous in $t>0$ with values in $L^1\cap C_0$, by its mixture representation and recursion. The same estimates, together with $\|v_n(t)\|_1=c_n(t)$, show that the sum has this continuity as well.

The calculation preceding \eqref{e4.5}, justified by Tonelli's theorem, gives the mild equation \eqref{eC.1}.
To verify minimality and the comparison assertion, start Picard iteration from $W_z^{[0]}(t)=zp_t$ and put
\[
 W_z^{[m+1]}(t)=zp_t+\frac12\int_0^t
                    P_{t-s}\bigl((W_z^{[m]}(s))^2\bigr)\,ds.
\]
Every nonnegative mild solution dominates these increasing iterates. The kernel recursion also gives, by induction,
\[
 W_z^{[m]}(t,x)\ge\sum_{n=1}^{m+1}z^nv_n(t,x).
\]
Indeed, when $2\le n\le m+2$, both indices in each product $v_kv_{n-k}$ are at most $m+1$. Letting $m\to\infty$ proves domination of the entire series. On its convergence interval the series is itself a mild solution, so the iterates converge to it and it is minimal.

For $a<t<b$, the semigroup property gives
\[
 W_z(t)=P_{t-a}W_z(a)+\frac12\int_a^tP_{t-s}(W_z(s)^2)\,ds.
\]
Bounded mild solutions are classical at positive times by semilinear parabolic regularity; see \cite[Remark~51.11]{QuittnerSouplet2007}. Moreover,
\[
 zp_t(x)\,dx\Rightarrow z\delta_0,\qquad
 \sum_{n\ge2}z^nc_n(t)
 =t^{-1/2}\{C(z\sqrt t)-z\sqrt t\}=O(\sqrt t).
\]
The nonlinear part tends to zero in $L^1$ as $t\downarrow0$, proving the claimed trace.

For $a_0\in(0,R_*^2)$, apply the local theory and blow-up alternative in \cite[Proposition~16.1 and Remark~51.11]{QuittnerSouplet2007} to $W_1(a_0)\in C_0(\R)$ and the nonlinearity $w^2/2$. The local lifespan depends only on the sup norm, giving the stated alternative. Uniqueness identifies the continuation with the series on their overlap and makes it independent of $a_0$. To preserve integrability, if $\|W_1(t)\|_\infty\le K$ on $[a_0,b]$, comparison with the linear equation gives
\[
 0\le W_1(t,x)\le e^{K(t-a_0)/2}P_{t-a_0}W_1(a_0)(x),\qquad
 \|W_1(t)\|_1\le e^{K(t-a_0)/2}\|W_1(a_0)\|_1.
\]
Thus the continuation stays in $L^1\cap C_0$ before $T_*$. The semigroup property joins the shifted mild formula to \eqref{eC.1}, preserving the original equation and initial trace.
\end{proof}

\subsection{Mass away from the blow-up point}\label{sC.2}
The following cutoff estimate supplies the exterior bound used in the proof of Theorem~\ref{t4.1}.

\begin{lemma}\label{lC.2}
Let $0<t_1<T<\infty$, and let $w\ge0$ be a classical solution of
\[
 \partial_tw=\tfrac12\partial_{xx}w+\tfrac12w^2
 \quad\text{on }(t_1,T)\times\R,
 \qquad w\in C([t_1,T);L^1(\R)\cap C_0(\R)).
\]
If, for a fixed $\eta>0$,
\[
 M:=\sup_{t_1\le t<T}\sup_{|x|\ge\eta/2}w(t,x)<\infty,
\]
then
\[
 \sup_{t_1\le t<T}\int_{|x|\ge\eta}w(t,x)\,dx<\infty.
\]
\end{lemma}

\begin{proof}
Choose smooth cutoffs $0\le\chi,\psi\le1$ such that $\chi=0$ on $[-\eta/2,\eta/2]$, $\chi=1$ for $|x|\ge\eta$, $\psi=1$ on $[-1,1]$, and $\psi=0$ outside $[-2,2]$, with $\psi$ even and nonincreasing on $[0,\infty)$. Set
\[
 \chi_R(x)=\chi(x)\psi(x/R),\qquad
 F_R(t)=\int_\R\chi_R(x)w(t,x)\,dx.
\]
Testing the equation against $\chi_R$ gives
\[
 F_R'(t)=\frac12\int_\R\chi_R''w
                   +\frac12\int_\R\chi_Rw^2.
\]
For $R>\max\{1,2\eta\}$, the supports of $\chi'$ and $\psi'(x/R)$ are disjoint. The term $\chi''\psi(x/R)$ is supported in $\eta/2\le|x|\le\eta$, while $R^{-2}\chi\psi''(x/R)$ is supported in $R\le|x|\le2R$. The assumed bound on $w$ therefore yields
\[
 \left|\int_\R\chi_R''w\right|\le C_\eta+CM/R,
 \qquad \int_\R\chi_Rw^2\le MF_R(t).
\]
Since $F_R(t_1)\le\|w(t_1)\|_1$, Gronwall's inequality gives a bound independent of large $R$:
\[
 \sup_{t_1\le t<T}F_R(t)
 \le\bigl(\|w(t_1)\|_1+C_{\eta,M}(T-t_1)\bigr)
                         e^{M(T-t_1)/2}.
\]
As $R\uparrow\infty$, $\chi_R\uparrow\chi$. Monotone convergence and $\chi=1$ on $\{|x|\ge\eta\}$ prove the conclusion.
\end{proof}

\subsection{Convergence of the heat--reaction splitting}\label{sC.3}
The nonlinear product formula of Br\'ezis--Pazy gives convergence of the splitting iterates in $L^1\cap C_0$. We verify its hypotheses in the two norms needed for pointwise evaluation and spatial integration.

\begin{lemma}\label{lC.3}
Let $\phi\in C_c^\infty(\R)$ be nonnegative and let $V_\lambda$ solve \eqref{e5.8}. For $\Delta=t/n$, define
\[
 w_0(x,\lambda)=\lambda\phi(x),\qquad
 w_{j+1}(x,\lambda)=P_\Delta\left[\frac{w_j(\cdot,\lambda)}{1+\Delta w_j(\cdot,\lambda)/2}\right](x).
\]
For every fixed $t\ge0$ and $\lambda\ge0$,
\[
 \|w_n(\cdot,\lambda)-V_\lambda(t)\|_1
 +\|w_n(\cdot,\lambda)-V_\lambda(t)\|_\infty\longrightarrow0.
\]
\end{lemma}

\begin{proof}
Let $\mathcal X=L^1(\R)\cap C_0(\R)$, with norm $\|a\|_{\mathcal X}=\|a\|_1+\|a\|_\infty$, and let $B$ be the generator of $P_t$ on $\mathcal X$. On its nonnegative cone define
\[
 \mathcal A a=-Ba+\tfrac12a^2,
 \qquad D(\mathcal A)=D(B)\cap\mathcal X_+.
\]
We verify the hypotheses of the nonlinear product formula \cite[Corollary~4.3]{BrezisPazy1972}. The domain is dense in $\mathcal X_+$ by heat regularization. For $f\in\mathcal X_+$ and $h>0$, the equation $a+h\mathcal A a=f$ is equivalent to
\[
 a=\bigl((1+hM)I-hB\bigr)^{-1}
       \bigl(f+hMa-\tfrac h2a^2\bigr),
 \qquad M=\|f\|_\infty.
\]
The right-hand side maps $\{a\in\mathcal X:0\le a\le M\}$ into itself and has Lipschitz constant at most $hM/(1+hM)<1$. Hence it has a fixed point in $D(\mathcal A)$. Comparison for the difference equation gives, for $a,b\in D(\mathcal A)$,
\[
 |a-b|\le(I-hB)^{-1}
       |(I+h\mathcal A)a-(I+h\mathcal A)b|.
\]
Since the heat resolvent contracts both norms, $\mathcal A$ is accretive and its resolvent is defined on $\mathcal X_+$.

The maps $S_\Delta=P_\Delta R_\Delta$, with $R_\Delta(a)=a/(1+\Delta a/2)$, are contractions on $\mathcal X_+$. For every $a\in D(\mathcal A)$,
\[
 \frac{a-S_\Delta a}{\Delta}
 =\frac{a-P_\Delta a}{\Delta}
   +P_\Delta\frac{a^2}{2(1+\Delta a/2)}
 \longrightarrow -Ba+\tfrac12a^2=\mathcal A a
 \quad\text{in }\mathcal X.
\]
In Corollary~4.3 take $C=\mathcal X_+$ and $\omega=0$. The cone is closed and convex, $\overline{D(\mathcal A)}=C$, $C\subset R(I+h\mathcal A)$ for every $h>0$, and the two product-formula conditions follow from the contraction bound (with Lipschitz bound $M(\Delta)=1$) and the consistency limit above. Since $\lambda\phi\in D(\mathcal A)$, the classical solution $V_\lambda$ is the semigroup orbit starting from $\lambda\phi$. The nonlinear product formula of Br\'ezis--Pazy \cite[Corollary~4.3]{BrezisPazy1972} therefore gives $S_{t/n}^n(\lambda\phi)\to V_\lambda(t)$ in $\mathcal X$.
\end{proof}

\section*{Statement on AI use}
The mathematical results and principal proofs were obtained by the author. During the preparation of the manuscript, the author used OpenAI’s ChatGPT to assist with drafting and revising portions of the text, language editing, critical reading, checking mathematical arguments, and LaTeX formatting. The author reviewed and verified all AI-assisted changes and takes full responsibility for the final manuscript.

\end{document}